\documentclass[11pt,a4paper]{article}

\usepackage[utf8]{inputenc}
\usepackage[T1]{fontenc}
\usepackage[english]{babel}
\usepackage{lmodern}
\usepackage{amsmath,amssymb,amsthm,mathtools,mathrsfs,upref,esint}
\usepackage{graphicx,fancyhdr,colortbl,xcolor}
\usepackage{microtype}
\usepackage{comment}
\usepackage{authblk}

\makeatletter
\renewcommand{\@fnsymbol}[1]{%
  \ifcase#1\or *\or **\or ***\or
  \dagger\or \ddagger\else\@ctrerr\fi}
\makeatother

\definecolor{azul}{rgb}{0.1,0.6,0.86}
\definecolor{bluee}{rgb}{0,0.33,0.55}
\definecolor{naranja}{RGB}{249,153,96}
\definecolor{myred}{RGB}{249,153,96}

\usepackage[
 colorlinks=true,
 linkcolor=azul,
 citecolor=azul,
 urlcolor=azul
]{hyperref}

\theoremstyle{plain}

\newtheorem{teo}{Theorem}[section]

\newtheorem{theorem}[teo]{Theorem}
\newtheorem{lemma}[teo]{Lemma}
\newtheorem{corollary}[teo]{Corollary}
\newtheorem{proposition}[teo]{Proposition}

\theoremstyle{definition}

\theoremstyle{remark}

\newtheorem{remark}[teo]{Remark}

\numberwithin{equation}{section}

\def\bdem{\begin{proof}}
\def\edem{\end{proof}}

\newcommand{\avg}{\fint}

\newcommand{\norm}[1]{\left\|#1\right\|}

\newcommand{\1}{\mathbf 1}

\def\Z{\mathbb{Z}}
\def\R{\mathbb{R}}
\def\Q{\mathbb{Q}}

\def\D{\mathcal{D}}

\DeclareMathOperator{\CZO}{CZO}

\newcommand{\ku}{\overline\kappa_X}
\newcommand{\kl}{\underline\kappa_X}

\newcommand{\Cw}{C_{\mathrm{CF}}^{w}}
\newcommand{\Cz}{C_{\mathrm{CF}}^{0}}
\newcommand{\Ssharp}{M_s^{\#,d}}
\newcommand{\Sall}{M_s^{\#}}
\newcommand{\weak}{L^1\to L^{1,\infty}}

\begin{document}

\title{Quantitative Coifman--Fefferman inequalities
in rearrangement-invariant and weighted Lorentz spaces}

\author[1]{Elona Agora\thanks{%
\texttt{elona.agora@cunef.edu}.
Partially supported by Grant PID2022-142202NB-I00.}}

\author[2]{Jorge Antezana\thanks{%
\texttt{jorge.antezana@ub.edu}.
Partially supported by Grant PID2024-160033NB-I00.}}

\affil[1]{Department of Mathematics\\
CUNEF Universidad, Madrid, Spain}

\affil[2]{Department of Mathematics and Computer Science\\
Universitat de Barcelona, Barcelona, Spain}

\date{}

\maketitle

\begin{abstract}
\setlength{\emergencystretch}{2em}

We establish quantitative Coifman--Fefferman inequalities in rearrangement-invariant Banach function spaces and
weighted Lorentz spaces. Our approach is based on rearrangement estimates involving median oscillations
and quantitative sharp maximal estimates. In both settings, the estimates depend on the structural constants of the
Calder\'on--Zygmund operators. In the rearrangement-invariant setting, we obtain additive operator bounds in terms of
integrals of the dilation function, while in the weighted Lorentz setting we obtain estimates for the full range $0<r<\infty$, with explicit dependence on the weight constants.

As a first application, we obtain explicit bounds for Calder\'on--Zygmund operators on the real line in the spaces $L^{p,q}(u)$ for $1<p<\infty$, $1\le q<\infty$ and $u\in A_p$. 
In the more general setting $u\in A_\infty$, we also show that the joint dependence on $p$ and the
Fujii--Wilson constant in the Coifman--Fefferman estimate is optimal in order, uniformly in $1\leq q\leq\infty$. As a further application, we obtain explicit
uniform estimates for the sign-change operators associated with sufficiently regular orthonormal wavelet systems in both
settings. These estimates yield quantitative unconditionality bounds whenever the wavelets form a Schauder basis.
In separable rearrangement-invariant Banach function spaces with nontrivial Boyd indices, and in the weighted Lorentz
spaces considered here whenever the maximal operator is bounded on them (in particular, in $L^{p,q}(u)$), the wavelet
system is an unconditional basis, and our estimates give explicit bounds for its unconditionality constant.

\end{abstract}

\medskip


\medskip


\clearpage

\tableofcontents

\section{Introduction}

The Coifman--Fefferman inequality \cite{CF} asserts that, if $T$ is a
Calder\'on--Zygmund operator, $0<p<\infty$ and $u\in A_\infty$, then
\[
 \norm{Tf}_{L^p(u)}\le C\norm{Mf}_{L^p(u)}
\]
for every bounded, compactly supported $f$, where $M$ is the
Hardy--Littlewood maximal operator and $C$ depends on $T$, $p$ and $u$.
It transfers to $T$ the information available for $M$
and is particularly useful in situations where duality
or extrapolation arguments are not available. Our goal is to obtain quantitative Coifman--Fefferman
inequalities for Calder\'on--Zygmund operators in two
settings: rearrangement-invariant Banach function
spaces and weighted Lorentz spaces, with particular
emphasis on the dependence of the estimates on the
parameters of the underlying spaces and on the weights.

\medskip

Since the classical work of Coifman and Fefferman \cite{CF},
inequalities of this type in general function spaces have
been studied by extrapolation \cite{CGMP}.
In weighted Lebesgue spaces $L^p(u)$, Ortiz-Caraballo, P\'erez and Rela
\cite{OPR} showed that one can take
$$
C\le c_{n,T}\max(1,p)[u]_{A_\infty},
$$
where $[u]_{A_\infty}$ denotes the
Fujii--Wilson constant.

\medskip

In the weighted setting, we consider the spaces
$\Lambda_u^r(w)$, where $u$ is a weight on $\R^n$ and
$w$ is a weight on $(0,\infty)$, with primitive $W(t)=\int_0^t w(v)\,dv$. 
Carro, Li, Soria and Sun \cite{CLSS} established the boundedness of 
Calderón--Zygmund operators on $\Lambda_u^r(w)$, for $1<r<\infty$, under the 
conditions $u\in A_\infty$, $w\in B_\infty^*$ and the 
boundedness of the Hardy--Littlewood maximal operator on 
$\Lambda_u^r(w)$. More recently, Baena-Miret \cite[Corollary 4.1]{BM}
extended these boundedness results to the range
$0<r<\infty$. To obtain a quantitative counterpart to these boundedness
results, we investigate how the constant in the corresponding
Coifman--Fefferman inequality depends on the weights $u$ and $w$. For the full range $0<r<\infty$, we obtain an
estimate that is linear in both $[u]_{A_\infty}$
and $[w]_{B_\infty^*}$, apart from a factor
involving the doubling constant of the primitive
of $w$. In the particular 
case of the spaces $L^{p,q}(u)$, with $1<p<\infty$ and $u\in A_\infty$,  we show that the resulting 
dependence on $p$ and $[u]_{A_\infty}$ is optimal in order, 
uniformly in $1\leq q\leq \infty$. 

\medskip

In the rearrangement-invariant setting, our estimates are
expressed in terms of two integrals of the dilation function,
which provide quantitative counterparts to the Boyd-index
conditions. For a rearrangement-invariant (r.i.) Banach function space \(X\), let $h_X$ denote its dilation function and
$\beta_X\le\alpha_X$ its Boyd indices, with the convention
that $h_{L^p}(t)=t^{1/p}$. We introduce the quantities
\begin{equation}\label{eq:kintro}
 \ku (\lambda)=\int_\lambda^\infty \frac{h_X(t)}{t^2}\,dt,\qquad
 \kl(\lambda)=\int_0^\lambda \frac{h_X(t)}{t}\,dt
 \quad(\lambda>0).
\end{equation}
We write $\ku=\ku(1)$ and $\kl=\kl(1)$.
Their finiteness is equivalent to the Boyd-index
conditions $\alpha_X<1$ and $\beta_X>0$, respectively.
For example, if $X=L^p$,
$1<p<\infty$, then $\ku=p'$ and
$\kl(\lambda)=p\lambda^{1/p}$, where $p'=p/(p-1)$.
Unlike the Boyd indices alone, these quantities retain
information on the entire dilation function. 

\medskip

To prove the Coifman–Fefferman inequalities, we follow the rearrangement approach of Bagby 
and Kurtz \cite{BK1,BK2}  and Ortiz-Caraballo, 
P\'erez and Rela \cite{OPR}, using local oscillations 
around medians. The notation and definitions for the spaces $\Lambda_u^r(w)$ and the classes $A_p$, $A_\infty$,
$B_\infty^*$ and $\Delta_2$ are recalled in
Section~\ref{sec:prelim}. The following theorem summarizes our Coifman--Fefferman
estimates. Here $M$ denotes the non-centered
Hardy--Littlewood maximal operator, and $\CZO(1,A,B)$
is the class of Calder\'on--Zygmund operators described
in Section~\ref{sec:prelim}.

\begin{theorem}\label{thm:mainCF}
Let $T\in\CZO(1,A,B)$ on $\R^n$ and $0<s<1$.
For bounded, compactly supported $f$ the following
inequalities hold.
\begin{itemize}
\item[(i)] If $X$ is a r.i. Banach function space with
$\beta_X>0$, then
\[
    \norm{Tf}_X\leq
    \Cz(s;n,A,B)\kl(4)\norm{Mf}_X.
\]
If, in addition, $\alpha_X<1$, then the canonical
extension of $T$ to $X$ satisfies
\begin{equation}\label{eq:mainri}
    \norm{T}_{X\to X}\leq
    L_n(A,B)\bigl(2\ku+\kl\bigr).
\end{equation}

\item[(ii)] Let $0 < r<\infty$, $u\in A_\infty$,
$w\in B_\infty^*$ and $W\in\Delta_2$. Then
\begin{equation}\label{eq:mainweighted}
\|Tf\|_{\Lambda_u^r(w)}
\leq \Cw(s;n,A,B)\,
c_r[u]_{A_\infty}[w]_{B_\infty^*}
[W]_{\Delta_2}^{2/r}
\|Mf\|_{\Lambda_u^r(w)},
\end{equation}
where
\[
c_r=
\begin{cases}
r, & r\geq 1,\\[2pt]
\dfrac{(1+r)^{1+1/r}}{r}, & 0<r<1.
\end{cases}
\]
Consequently, if $M$ is bounded on $\Lambda_u^r(w)$,
the same estimate holds for the extended operator
and gives the corresponding operator bound.
\end{itemize}
The constants $\Cz$ and $\Cw$ are given explicitly
in \eqref{eq:CFconstants} below, and $L_n(A,B)$
is given in Lemma~\ref{lem:weak}. 
\end{theorem}

Throughout the paper, the labels $0$ and $w$ refer to the unweighted and weighted cases, respectively, and should not be confused with the weights themselves.  The operator bound \eqref{eq:mainri} is not derived from the Coifman--Fefferman inequality: it follows from a direct rearrangement estimate of Calder\'on type,
$(Tf)^*\le L_n(A,B)\,(2Pf^*+Qf^*)$, where $P$ and $Q$ denote the Hardy
operator and its adjoint, in the spirit of \cite{Boyd} and \cite[Chapter~3]{BS}; see also \cite{AABC} for related pointwise
estimates. The dependence of this bound on the quantities associated with the dilation
function is additive, and it improves on the bound obtained by combining
the first inequality in (i) with the maximal theorem; see Remark~\ref{rem:kappa}.
In the particular case of $L^{p,q}(u)$, we also show
that the dependence on $p$ and $[u]_{A_\infty}$ in the
Coifman--Fefferman estimate is optimal in order,
already in dimension one; see Proposition~\ref{prop:CFsharp}.
Combining these estimates with quantitative bounds for
the Hardy--Littlewood maximal operator, we obtain
quantitative operator bounds on $L^{p,q}(u)$ for
$1<p<\infty$, $1\le q<\infty$ and $u\in A_p$.
In dimension one, these bounds are fully explicit;
see Corollary~\ref{cor:explicitT}.

\medskip
As an application of these estimates, we establish
the unconditional basis property of sufficiently
regular wavelet systems in rearrangement-invariant
Banach function spaces and in general weighted
Lorentz spaces under appropriate assumptions.
The latter include both weighted Lebesgue spaces
and classical Lorentz spaces. We also obtain
quantitative bounds for the unconditionality constants
in both settings. Let $\psi\in L^2(\R)$ be such that, following
Daubechies' convention \cite{Daubechies},
\[
 \psi_{j,k}(x)=2^{-j/2}\psi(2^{-j}x-k),
 \qquad j,k\in\Z,
\]
forms an orthonormal basis of $L^2(\R)$.
Given a family of signs
$\varepsilon=\{\varepsilon_{j,k}\}_{j,k\in\Z}$,
with $\varepsilon_{j,k}\in\{-1,1\}$, we define on
$L^2(\R)$ the sign-change operator
\begin{equation}\label{eq:sign}
 M_\varepsilon f=
 \sum_{j,k\in\Z}\varepsilon_{j,k}
 \langle f,\psi_{j,k}\rangle\psi_{j,k}.
\end{equation}
Whenever the wavelet system is a Schauder basis
of a Banach or quasi-Banach space $X$ of functions, its unconditionality is equivalent to the uniform boundedness of the
corresponding sign-change operators.
In weighted Lorentz spaces we measure the same
constant with respect to the specified Lorentz
functional, which need not itself be a norm.

\medskip

The relation between wavelet unconditionality and
singular integral estimates is classical.
For the Haar system in $L^p$, Burkholder's inequality gives the sharp unconditionality constant
$\max(p,p')-1$ for $1<p<\infty$; see \cite{Burkholder}.
Soardi \cite{Soardi} established unconditionality
results for regular wavelets in separable
rearrangement-invariant spaces with nontrivial Boyd
indices. Weighted results for wavelets were obtained,
among others, by Lemari\'e-Rieusset \cite{Lemarie},
Garc\'ia-Cuerva and Kazarian \cite{GCK2}, and
Aimar, Bernardis and Mart\'in-Reyes \cite{Aimar}.

\medskip

The starting point for this application is the classical observation that the operators in \eqref{eq:sign} form a uniformly controlled family of Calder\'on--Zygmund operators;
 see \cite[Lemma 9.1.5]{Daubechies}.
Throughout the wavelet applications we assume that
$\psi\in C^1(\R)$ and, for some $\eta>0$ and
$c_\eta>0$,
\begin{equation}\label{eq:decay}
 |\psi(x)|,\ |\psi'(x)|\le
 \frac{c_\eta}{(1+|x|)^{2+2\eta}},
 \qquad x\in\R.
\end{equation}
The decay in \eqref{eq:decay} is stronger than the one
assumed in \cite{Daubechies}; see Remark~\ref{rem:decay}.
These conditions hold for sufficiently regular
members of several classical families, including
Meyer, Battle--Lemari\'e and compactly supported
Daubechies wavelets, as well as symlets and coiflets
of sufficiently high regularity.
We prove in Section~\ref{sec:wavelets} that the
operators $M_\varepsilon$ belong to the class
$\CZO(1,A_\psi,1)$, in the notation of
Section~\ref{sec:prelim}, where
\begin{equation}\label{eq:Apsi}
 A_\psi=
 \left(72+\frac{108}{1-4^{-\eta}}\right)c_\eta^2.
\end{equation}

Applying Theorem~\ref{thm:mainCF} to these operators,
we obtain the following estimates. For either an r.i.
Banach function space or a weighted Lorentz space $X$,
we write
$$
 C_U=\sup_\varepsilon\norm{M_\varepsilon}_{X\to X}.
$$
Whenever the wavelet system is a Schauder basis of $X$
and $C_U<\infty$, this quantity is its unconditionality
constant, with respect to the given norm or Lorentz
functional.

\begin{theorem}\label{thm:mainwavelets}
Suppose that $\psi\in C^1(\R)$ satisfies
\eqref{eq:decay} and generates an orthonormal
wavelet basis of $L^2(\R)$.
Let $A_\psi$ be as in \eqref{eq:Apsi}.
Then the following statements hold, with the estimates
in (ii) and (iii) valid for every $0<s<1$.

\begin{itemize}

\item[(i)] If $X$ is a r.i. Banach function space with
$0<\beta_X\leq\alpha_X<1$, then
\[
 C_U
 \leq (10+4A_\psi)\bigl(2\ku+\kl\bigr).
\]
If $X$ is separable, the wavelet system is an
unconditional basis of $X$.
\item[(ii)]  Under the hypotheses of Theorem~\ref{thm:mainCF}(ii),
if $M$ is bounded on $\Lambda_u^r(w)$, then
\[
 C_U\le
 C_{\mathrm{CF}}^w(s;1,A_\psi,1)\,
 c_r[u]_{A_\infty}[w]_{B_\infty^*}
 [W]_{\Delta_2}^{2/r}
 \|M\|_{\Lambda_u^r(w)\to\Lambda_u^r(w)}.
\]
Moreover, the wavelet system is an unconditional basis
of $\Lambda_u^r(w)$.
\item[(iii)] If $1<p<\infty$, $1\leq q<\infty$,
and $u\in A_p$, the wavelet system is an
unconditional basis of $L^{p,q}(u)$ and its
unconditionality constant satisfies
\begin{align*}
 C_U
 &\leq 4\,\Cw(s;1,A_\psi,1)\,
 p4^{1/p}(4 e p')^{1/\min(p,q)}\, 
 [u]_{A_p}^{1/p}
 [\sigma]_{A_\infty}^{1/\min(p,q)}
 [u]_{A_\infty},
\end{align*}
with $\sigma=u^{1-p'}$.
\end{itemize}
\end{theorem}
The bounds in Theorem~\ref{thm:mainwavelets} are not numerically sharp. In particular, when
$X=L^2(\R)$, orthonormality gives
$\norm{M_\varepsilon}_{L^2\to L^2}=1$.
For $X=L^p$, however, the dependence on $p$ in the
bound in Theorem~\ref{thm:mainwavelets}(i) is of order
$2p'+p$
which is comparable to $\max(p,p')$.
Our aim is to make explicit the dependence on the
wavelet kernel and the parameters of the underlying
function space, rather than to claim optimality for
the resulting numerical constants.
In the weighted Lorentz setting, the factor
$[u]_{A_\infty}$ comes from the Coifman--Fefferman
step. The remaining $A_p$ and $A_\infty$ constants
arise from the maximal operator estimate of
Accomazzo et al.~\cite{Accomazzo}.

\medskip

The paper is organized as follows. In
Section~\ref{sec:prelim} we recall the notation and basic
facts needed in the proofs. In Section~\ref{sec:rearr}
we establish the rearrangement and sharp maximal
estimates, and in Sections~\ref{sec:ri}
and~\ref{sec:weighted} we prove the quantitative bounds
on rearrangement-invariant and weighted Lorentz spaces,
respectively. Section~\ref{sec:wavelets} gives the
uniform kernel estimates and addresses the convergence of the wavelet
expansions. Finally, Appendix~\ref{app:constants} contains the proof
of the weak-type estimate of Lemma~\ref{lem:weak}, in which the constant is
tracked.

\section{Preliminaries}\label{sec:prelim}
All cubes in $\R^n$ have sides parallel to the coordinate axes. We denote by $M$ the non-centered Hardy--Littlewood maximal operator,
\[
 Mf(x)=\sup_{Q\ni x}\avg_Q |f(y)|\,dy.
\]
Given $A,B>0$, a Calder\'on--Zygmund operator $T\in\CZO(1,A,B)$ is a linear operator bounded on $L^2(\R^n)$ with norm at most $B$, admitting off the support of a compactly supported test function the representation
\[
 Tf(x)=\int_{\R^n}K(x,y)f(y)\,dy.
\]
The kernel satisfies, for $x\ne y$,
\begin{equation}\label{eq:size}
 |K(x,y)|\le A|x-y|^{-n},
\end{equation}
and the smoothness conditions
\begin{equation}\label{eq:smooth}
 |K(x,y)-K(z,y)|\le \frac{A|x-z|}{(|x-y|+|z-y|)^{n+1}}
\end{equation}
whenever $|x-z|\le\tfrac12\max(|x-y|,|z-y|)$, together with the analogous condition in the second variable. The off-support representation extends to compactly supported $L^2$ functions by approximation. All operator inequalities are understood almost everywhere.

\subsection{Rearrangement-invariant spaces}
We use the terminology of Bennett and Sharpley \cite{BS}. Let $X$ be a rearrangement-invariant Banach function space with the Fatou property, and let $\overline X$ be its representation space on $(0,\infty)$. For $t>0$ let
$$
h_X(t)=\norm{E_{1/t}}_{\overline X\to\overline X},
$$
where $E_a g(t)=g(at)$. The upper and lower Boyd indices are given by
\[
 \alpha_X=\inf_{t>1}\frac{\log h_X(t)}{\log t},\qquad
 \beta_X=\sup_{0<t<1}\frac{\log h_X(t)}{\log t},
 \qquad 0\le\beta_X\le\alpha_X\le1.
\]
The function $h_X$ is nondecreasing and submultiplicative, and
$$
\min(1,t)\le h_X(t)\le\max(1,t).
$$
 The Boyd indices characterize the boundedness of the Hardy operators
\[
 Pg(t)=\frac1t\int_0^t g(v)\,dv,\qquad Qg(t)=\int_t^\infty g(v)\,\frac{dv}{v}:
\]
$P$ is bounded on $\overline X$ if and only if $\alpha_X<1$, and $Q$ is bounded if and only if $\beta_X>0$. The Lorentz--Shimogaki theorem \cite{Lorentz,Shimogaki} characterizes the boundedness of $M$ on $X$ by $\alpha_X<1$. Boyd's theorem \cite{Boyd} characterizes the boundedness of the Hilbert transform by the two nontrivial Boyd-index conditions.

\subsection{Weighted Lorentz spaces}
Let $u$ be a positive locally integrable weight on $\R^n$ and $w$ a positive locally integrable weight on $(0,\infty)$, with
$$
0<W(t):=\int_0^t w(v)\,dv<\infty
$$
for every $t>0$. Write
$$
u(E)=\int_E u(x)\,dx.
$$
 The distribution function and decreasing rearrangement of $f$ with respect to $u$ are
\[
 d_f^u(\lambda)=u\{x:|f(x)|>\lambda\},\qquad f_u^*(t)=\inf\{\lambda>0:d_f^u(\lambda)\le t\}.
\]
For $0<r<\infty$, the weighted Lorentz space $\Lambda_u^r(w)$ consists of the functions for which
\[
 \norm{f}_{\Lambda_u^r(w)}=\left(\int_0^\infty f_u^*(t)^r w(t)\,dt\right)^{1/r}<\infty.
\]
In particular, $L^{p,q}(u)=\Lambda_u^q(w_{p,q})$
for $w_{p,q}(t)=t^{q/p-1}$ and $p,q>0$.
We use the usual rearrangement functional
\[
 \norm{f}_{L^{p,q}(u)}
 =\left(\int_0^\infty
 (f_u^*(t))^q t^{q/p-1}\,dt\right)^{1/q}.
\]
For $0<p<\infty$, the corresponding weak Lorentz
functional is defined by
\[
 \norm{f}_{L^{p,\infty}(u)}
 =\sup_{t>0}t^{1/p}f_u^*(t)
 =\sup_{\lambda>0}\lambda d_f^u(\lambda)^{1/p}.
\]
The weight $u$ determines the measure used in the rearrangement, whereas $w$ acts on the rearrangement variable. In general the spaces are not rearrangement-invariant with respect to Lebesgue measure unless $u$ is constant. When $W$ is doubling the functional defining $\Lambda_u^r(w)$ is a complete quasi-norm (see \cite{CRS}); it is a norm under additional assumptions. In particular, for $1<p<\infty$ and $1\le q<\infty$, the functional defining $L^{p,q}(u)$ is equivalent to a Banach norm. Recall that $W$ is doubling, equivalently, $W\in\Delta_2$ if
\[
 [W]_{\Delta_2}:=\sup_{t>0}\frac{W(2t)}{W(t)}<\infty.
\]

\medskip

For $1<p<\infty$, the Muckenhoupt class $A_p$ consists of weights with
\[
 [u]_{A_p}=\sup_Q\left(\avg_Q u\right)\left(\avg_Q u^{-1/(p-1)}\right)^{p-1}<\infty.
\]
We also recall that $u\in A_1$ if $Mu\leq Cu$
almost everywhere for some finite constant $C$.
We write $A_\infty=\bigcup_{p>1}A_p$.
We use the Fujii--Wilson constant
\[
 [u]_{A_\infty}=\sup_Q\frac{1}{u(Q)}\int_Q M(u\1_Q)(x)\,dx.
\]
It is at least one. We recall two classes of weights on $(0,\infty)$ that are naturally
related to the Hardy operator and its adjoint. For $1<p<\infty$,
the Ari\~no--Muckenhoupt class $B_p$ consists of those weights $w$
for which
\[
 [w]_{B_p}:=\sup_{t>0}\frac{1}{W(t)}
 \int_t^\infty\left(\frac{t}{v}\right)^p w(v)\,dv<\infty.
\]
The Neugebauer class $B_\infty^*$ consists of those weights $w$
for which
\[
 [w]_{B_\infty^*}:=\sup_{t>0}\frac{1}{W(t)}
 \int_0^t\log\left(\frac{t}{v}\right)w(v)\,dv<\infty.
\]
By Tonelli's theorem, the latter constant can equivalently be
written as
\[
 [w]_{B_\infty^*}=\sup_{t>0}\frac{1}{W(t)}
 \int_0^t\frac{W(v)}{v}\,dv.
\]
The conditions $w\in B_p$ and $w\in B_\infty^*$ characterize
the boundedness of $P$ and $Q$, respectively, on the cone of
nonnegative decreasing functions in $L^p(w)$; see
\cite{AM,Neugebauer}. Moreover, if $\Lambda^p(w)$ is a
rearrangement-invariant Banach function space, then
(see \cite{AACS})
\[
 \alpha_{\Lambda^p(w)}<1\Longleftrightarrow w\in B_p,
 \qquad
 \beta_{\Lambda^p(w)}>0\Longleftrightarrow w\in B_\infty^*.
\]

\section{Rearrangement estimates}\label{sec:rearr}

We obtain quantitative Coifman--Fefferman estimates by applying
rearrangement-type inequalities involving sharp maximal functions
(see \cite{OPR,Perez}). Although for the rearrangement-invariant setting we only
need the case $u\equiv 1$, we formulate the following
estimates for general $A_\infty$ weights, as they will
also be used in the weighted Lorentz setting.
\medskip

Let $\mathcal D$ denote the standard dyadic grid
in $\R^n$. For each $Q\in\mathcal D$, its dyadic
parent is the unique cube $Q'\in\mathcal D$ such
that $Q\subsetneq Q'$ and $|Q'|=2^n|Q|$. 
For a real-valued measurable function $f$, a median $m_f(Q)$
of $f$ on $Q$ is a real number satisfying
(see \cite{Perez})
\[
 |\{x\in Q:f(x)>m_f(Q)\}|\leq\frac{|Q|}{2},
 \qquad
 |\{x\in Q:f(x)<m_f(Q)\}|\leq\frac{|Q|}{2}.
\]

Throughout this section, medians are taken with respect
to Lebesgue measure. We fix one median for each cube,
using the same median for a dyadic cube and its interior.
For $0<s<1$, we define the local $s$-oscillation of
$f$ on $Q$ by
\[
 \operatorname{osc}_s(Q,f):=
 \left(\frac{1}{|Q|}\int_Q
 |f(y)-m_f(Q)|^s\,dy\right)^{1/s}.
\]
The dyadic $s$-sharp maximal function defined through
medians is
\[
 \Ssharp f(x):=
 \sup_{\substack{Q\in\D\\Q\ni x}}\operatorname{osc}_s(Q,f).
\]
This is the dyadic sharp oscillation used in the
exponential-decay argument below, following
\cite[Lemma~3.45]{Perez}. Note that this definition
differs from $(M^{\#,d}(|f|^s))^{1/s}$, where
$M^{\#,d}$ denotes the usual dyadic sharp maximal
function. We also set
\[
 \Sall f(x):=\sup_{Q\ni x}\operatorname{osc}_s(Q,f),
\]
where the supremum is taken over all open cubes.
In particular, $\Sall f$ is measurable and
$\Ssharp f\leq\Sall f$ almost everywhere.

\begin{lemma}\label{lem:exp}
Let $f\in L^1_{\mathrm{loc}}(\R^n)$ be real-valued
and $0<s<1$. For $t>0$, set
\begin{equation}
 \phi(t)=\sup_{Q\in\mathcal D}\frac1{|Q|}
 |\{x\in Q:|f(x)-m_f(Q)|>t\Ssharp f(x)\}|.
\end{equation}
Then
\begin{equation}\label{eq:exp}
 \phi(t)\leq c_1e^{-c_2t},
\end{equation}
with
\[
 c_1=e^{1/\beta_{n,s}},
 \qquad
 c_2=\frac1{\beta_{n,s}},
 \qquad
 \beta_{n,s}=
 \frac{2^{(n+1)/s}+8^{1/s}}{\ln4}.
\]
Moreover, if $P,Q\in\mathcal D$, $Q\subset P$ and
$|P|=2^n|Q|$, then
\begin{equation}\label{eq:meddiff}
 |m_f(Q)-m_f(P)|
 \leq 2^{(n+1)/s}\operatorname{osc}_s(P,f).
\end{equation}
\end{lemma}

\begin{proof}
Recall that, by the definition of median, for any real
constant $a$,
\begin{equation}\label{medianconstant}
 |m_f(Q)-a|^s
 \leq\frac2{|Q|}\int_Q|f(y)-a|^s\,dy;
\end{equation}
see also \cite[(3.63)]{Perez}.
Indeed, $|f(y)-a|\geq|m_f(Q)-a|$ on a subset of $Q$
of measure at least $|Q|/2$. Taking $a=m_f(P)$ and using $|P|=2^n|Q|$, we obtain
\[
 |m_f(Q)-m_f(P)|^s
 \leq\frac{2^{n+1}}{|P|}
 \int_P|f(y)-m_f(P)|^s\,dy,
\]
which proves \eqref{eq:meddiff}. To prove the exponential decay estimate, we follow
the argument in \cite[Lemma~3.45]{Perez},
with some modifications. Fix a dyadic cube $Q$. If $\operatorname{osc}_s(Q,f)=0$,
then $f=m_f(Q)$ almost everywhere on $Q$ and there is
nothing to prove. Otherwise, consider the maximal dyadic
subcubes $Q_j$ of $Q$ satisfying
\[
 |m_f(Q_j)-m_f(Q)|
 >8^{1/s}\operatorname{osc}_s(Q,f).
\]
If $Q'_j$ denotes the dyadic parent of $Q_j$, then,
by maximality,
\[
 |m_f(Q'_j)-m_f(Q)|
 \leq8^{1/s}\operatorname{osc}_s(Q,f).
\]
Moreover, by \eqref{medianconstant},
\[
 8\operatorname{osc}_s(Q,f)^s
 <\frac2{|Q_j|}
 \int_{Q_j}|f(y)-m_f(Q)|^s\,dy.
\]
Since the cubes $Q_j$ are pairwise disjoint, summing
over $j$ gives
\[
 \sum_j|Q_j|\leq\frac14|Q|.
\]

On the other hand, the medians of $f$ over dyadic
cubes shrinking to $x$ converge to $f(x)$ almost
everywhere. This follows from \eqref{medianconstant}
with $a=f(x)$, the concavity of $t^s$ and the
Lebesgue differentiation theorem. Consequently,
\[
 |f(x)-m_f(Q)|
 \leq8^{1/s}\operatorname{osc}_s(Q,f)
\]
for almost every $x\in Q\setminus\bigcup_jQ_j$. Using \eqref{eq:meddiff} and the maximality of $Q_j$,
we also obtain, for $x\in Q_j$,
\begin{align*}
 |m_f(Q_j)-m_f(Q)|
 &\leq |m_f(Q_j)-m_f(Q'_j)|
       +|m_f(Q'_j)-m_f(Q)|\\
 &\leq 2^{(n+1)/s}\operatorname{osc}_s(Q'_j,f)
       +8^{1/s}\operatorname{osc}_s(Q,f)\\
 &\leq
 \left(2^{(n+1)/s}+8^{1/s}\right)\Ssharp f(x).
\end{align*}

Set
\[
 L=2^{(n+1)/s}+8^{1/s}.
\]
Since $\operatorname{osc}_s(Q,f)\leq \Ssharp f(x)$
for $x\in Q$, the preceding estimates yield, for $t>L$,
\begin{align*}
 |\{x\in Q:|f(x)&-m_f(Q)|>t\Ssharp f(x)\}|\\
 &\leq
 \sum_j|\{x\in Q_j:|f(x)-m_f(Q_j)|
 >(t-L)\Ssharp f(x)\}|\\
 &\leq\phi(t-L)\sum_j|Q_j|\leq\frac{|Q|}{4}\phi(t-L).
\end{align*}
Dividing by $|Q|$ and taking the supremum over all
dyadic cubes, we obtain
\begin{equation}\label{phirecurrence}
 \phi(t)\leq\frac14\phi(t-L),
 \qquad t>L.
\end{equation}

Recall that, by Chebyshev's inequality,
\[
 \phi(t)\leq\min\{1,t^{-s}\}.
\]
Since $s\ln L\geq\ln4$, by concavity of the logarithm,
for $1\leq t\leq L$ we have
\[
 s\ln t
 \geq\frac{t-1}{L-1}s\ln L
 \geq\frac{t-1}{L}\ln4.
\]
Consequently,
\[
 \phi(t)\leq
 \exp\left(\frac{1-t}{\beta_{n,s}}\right),
 \qquad 0<t\leq L,
\]
where $\beta_{n,s}=L/\ln4$. For $t>L$, choose a nonnegative integer $k$ such that
$k<t/L\leq k+1$. Iterating \eqref{phirecurrence},
we obtain
\begin{align*}
 \phi(t)
 &\leq4^{-k}\phi(t-kL)\leq4^{-k}
 \exp\left(\frac{1-t+kL}{\beta_{n,s}}\right)=\exp\left(\frac{1-t}{\beta_{n,s}}\right).
\end{align*}
This proves the desired estimate.
\end{proof}
We now state the rearrangement estimate that will be
used to obtain the Bagby--Kurtz type inequality.

\begin{theorem}\label{thm:rearr}
Let $u\in A_\infty$, $0<s<1$ and $0<\gamma<1$.
Then, for any real-valued $f\in L^1_{\mathrm{loc}}(\R^n)$,
\begin{equation}\label{eq:rearr}
 f_u^*(t)\leq
 c_{n,s,\gamma}[u]_{A_\infty}
 (\Ssharp f)_u^*(\gamma t)+f_u^*(2t),
 \qquad t>0,
\end{equation}
where
\begin{equation}\label{eq:cw}
 c_{n,s,\gamma}=c_w(n,s,\gamma)
 =2^{n+1}\beta_{n,s}
 \ln\left(\frac{32}{1-\gamma}\right),
\end{equation}
with $\beta_{n,s}$ as in Lemma~\ref{lem:exp}. For $u\equiv1$, the constant $c_{n,s,\gamma}$
may be replaced by
\begin{equation}\label{eq:c0}
 c_0(n,s,\gamma)
 =2^{(n+1)/s}+1+
 \beta_{n,s}\ln\left(\frac4{1-\gamma}\right).
\end{equation}
\end{theorem}

The proof of Theorem~\ref{thm:rearr} combines
Lemma~\ref{lem:exp} with the sharp reverse H\"older
inequality for $A_\infty$ weights and a dyadic covering
argument that controls the medians relative to the
rearrangement level. Iterating \eqref{eq:rearr},
we obtain a Bagby--Kurtz type estimate involving the
adjoint Hardy operator $Q$.

\begin{corollary}\label{cor:BK}
Let $u\in A_\infty$, $0<s<1$ and $0<\gamma<1$.
Then, for any real-valued $f\in L^1_{\mathrm{loc}}(\R^n)$
such that
\[
 \lim_{r\to\infty}f_u^*(r)=0,
\]
we have
\begin{equation}\label{eq:BK}
 f_u^*(t)\leq
 C_1[u]_{A_\infty}Q\left((\Ssharp f)_u^*\right)
 (\gamma t/2),
 \qquad t>0,
\end{equation}
where
\[
 C_1=\frac{c_{n,s,\gamma}}{\ln2}
 =\frac{2^{n+1}\beta_{n,s}}{\ln2}
 \ln\left(\frac{32}{1-\gamma}\right).
\]
For $u\equiv1$, the constant $C_1$ may be replaced by
$c_0(n,s,\gamma)/\ln2$.
\end{corollary}

\begin{proof}
Iterating \eqref{eq:rearr} $N+1$ times gives
\[
 f_u^*(t)\leq
 c_{n,s,\gamma}[u]_{A_\infty}
 \sum_{k=0}^N(\Ssharp f)_u^*(2^k\gamma t)
 +f_u^*(2^{N+1}t).
\]
Letting $N$ tend to infinity and using the decay
hypothesis yields
\[
 f_u^*(t)\leq
 c_{n,s,\gamma}[u]_{A_\infty}
 \sum_{k=0}^\infty g(2^k\gamma t),
\]
where $g=(\Ssharp f)_u^*$. Since $g$ is decreasing, for every $a>0$ and $k\geq0$,
\[
 g(2^ka)\leq\frac1{\ln2}
 \int_{2^{k-1}a}^{2^ka}g(r)\frac{dr}{r}.
\]
Taking $a=\gamma t$, we obtain
\[
 \sum_{k=0}^\infty g(2^k\gamma t)
 \leq\frac1{\ln2}
 \int_{\gamma t/2}^\infty g(r)\frac{dr}{r}
 =\frac1{\ln2}Qg(\gamma t/2),
\]
where $Q$ is the adjoint Hardy operator. Therefore,
\[
 f_u^*(t)\leq
 \frac{c_{n,s,\gamma}}{\ln2}[u]_{A_\infty}
 Q\left((\Ssharp f)_u^*\right)(\gamma t/2).
\]
The unweighted estimate follows in the same way,
using $c_0(n,s,\gamma)$ instead of $c_{n,s,\gamma}$.
\end{proof}
We now turn to the proof of Theorem~\ref{thm:rearr}.

\begin{proof}[Proof of Theorem~\ref{thm:rearr}]
The proof follows the arguments in \cite{Perez,OPR},
with a modification in the dyadic decomposition.
Fix $t>0$ and, for simplicity, write
\[
 S=\Ssharp f,\qquad
 a=f_u^*(2t),\qquad A=[u]_{A_\infty},
 \qquad \beta=\beta_{n,s}.
\]
We may assume that both rearrangements on the
right-hand side of \eqref{eq:rearr} are finite.
Choose $b>S_u^*(\gamma t)$ with $b>0$.
By the definition of rearrangement,
\[
 u(\{|f|>a\})\leq2t,
 \qquad
 u(\{S>b\})\leq\gamma t.
\]

We first apply H\"older's inequality together with
the sharp reverse H\"older inequality for $A_\infty$
weights due to Hyt\"onen, P\'erez and Rela
\cite[Theorem~2.3]{HPR}. More precisely, taking
\[
 r=1+\frac1{2^{n+1}A-1},
 \qquad r'=2^{n+1}A,
\]
we have
\[
 \left(\frac1{|Q|}\int_Qu^r\right)^{1/r}
 \leq\frac{2^{1/r}}{|Q|}\int_Qu.
\]
Hence, for every measurable subset $E$ of a cube $Q$,
\[
 u(E)\leq
 2^{1/r}\left(\frac{|E|}{|Q|}\right)^{1/r'}u(Q).
\]
Combining this estimate with Lemma~\ref{lem:exp},
we obtain, for every dyadic cube $Q$ and every $v>0$,
\begin{equation}\label{eq:weightexp}
 \begin{split}
 &u(\{x\in Q:|f(x)-m_f(Q)|>vS(x)\}) \leq
 2^{1/r}\exp\left(\frac{1-v}{\beta r'}\right)u(Q).
 \end{split}
\end{equation}
Consider now the sets
\[
 E=\{x:|f(x)|>a\},
 \qquad
 F=E\cup\{x:S(x)>b\}.
\]
Let $Q_j$ be the maximal dyadic cubes satisfying
\[
 u(F\cap Q_j)\geq\frac12u(Q_j).
\]
Such maximal cubes exist since $u(F)<\infty$ and the
$u$-measures of dyadic ancestors tend to infinity.
Indeed, if $P$ is a dyadic ancestor of a fixed cube $Q$,
the reverse H\"older estimate above gives
\[
 u(P)\geq2^{-1/r}u(Q)
 \left(\frac{|P|}{|Q|}\right)^{1/r'}.
\]
By the differentiation theorem applied to $u\1_F$
and $u$, the cubes $Q_j$ cover $F$ up to a null set.
Moreover, they are pairwise disjoint and satisfy
\begin{equation}\label{eq:Qsum}
 \sum_j u(Q_j)\leq2u(F).
\end{equation}
If $Q'_j$ denotes the dyadic parent of $Q_j$, then,
by maximality,
\[
 u(Q'_j\setminus F)>\frac12u(Q'_j).
\]
Set
$
 v_0=1+\beta(r'\ln4-\ln2).
$
Applying \eqref{eq:weightexp} to $Q'_j$,
we obtain
\[
 u(\{x\in Q'_j:|f(x)-m_f(Q'_j)|>v_0S(x)\})
 \leq\frac12u(Q'_j).
\]
Since $u(Q'_j\setminus F)>u(Q'_j)/2$,
there exists a point $x\in Q'_j\setminus F$ such that
\[
 |f(x)-m_f(Q'_j)|\leq v_0S(x).
\]
As $|f(x)|\leq a$ and $S(x)\leq b$ outside $F$,
it follows that
\[
 |m_f(Q'_j)|\leq a+v_0b.
\]

On the other hand, by \eqref{eq:meddiff},
\[
 |m_f(Q_j)-m_f(Q'_j)|
 \leq2^{(n+1)/s}\operatorname{osc}_s(Q'_j,f)
 \leq2^{(n+1)/s}S(x),
 \qquad x\in Q_j.
\]
Therefore, whenever $x\in Q_j$ and $S(x)\leq b$,
\begin{equation}\label{eq:median-control}
 |m_f(Q_j)|\leq
 a+\left(v_0+2^{(n+1)/s}\right)b.
\end{equation}

Set now
\[
 v_1=
 1+\beta\left(r'\ln\left(\frac8{1-\gamma}\right)
 -\ln2\right),
 \qquad
 C=v_0+2^{(n+1)/s}+v_1.
\]
For each $Q_j$, define
\begin{equation}\label{loseps}
 E_j=\{x\in Q_j:|f(x)-m_f(Q_j)|>v_1S(x)\}.
\end{equation}
By \eqref{eq:median-control}, we have
\[
 \{x\in Q_j:|f(x)|>a+Cb,\ S(x)\leq b\}
 \subseteq E_j.
\]
Moreover, applying \eqref{eq:weightexp}
and using the choice of $v_1$, we obtain
\[
 u(E_j)\leq\frac{1-\gamma}{4}u(Q_j).
\]

Let
\[
 I=u(\{x:|f(x)|>a+Cb,\ S(x)>b\}).
\]
Clearly, $I\leq\gamma t$. Since
$\{|f|>a+Cb\}\subseteq E$, we also have
\[
 \begin{split}
 u(F)
 &=u(E)+u(\{S>b\})-u(E\cap\{S>b\})\leq(2+\gamma)t-I.
 \end{split}
\]

Combining these estimates with \eqref{eq:Qsum},
we obtain
\begin{align*}
 u(\{x:|f(x)|>a+Cb\})
 &\leq I+\sum_j u(E_j)\leq I+\frac{1-\gamma}{4}\sum_j u(Q_j)\\
 &\leq I+\frac{1-\gamma}{2}
       \big((2+\gamma)t-I\big)\leq\gamma t+(1-\gamma)t=t.
\end{align*}
Consequently, by the definition of rearrangement
and letting $b\downarrow S_u^*(\gamma t)$,
we obtain
\[
 f_u^*(t)\leq C S_u^*(\gamma t)+f_u^*(2t).
\]
Recall that
$
 \beta\ln4=2^{(n+1)/s}+8^{1/s},
$
thus we have
\begin{align*}
 C
 &=2^{(n+1)/s}+2
   +\beta r'\ln\left(\frac{32}{1-\gamma}\right)
   -2\beta\ln2\\
 &=2-8^{1/s}
   +\beta r'\ln\left(\frac{32}{1-\gamma}\right)\leq\beta r'\ln\left(\frac{32}{1-\gamma}\right).
\end{align*}
Since $r'=2^{n+1}[u]_{A_\infty}$, it follows that
\[
 f_u^*(t)\leq
 c_{n,s,\gamma}[u]_{A_\infty}
 (\Ssharp f)_u^*(\gamma t)+f_u^*(2t),
\]
which proves \eqref{eq:rearr}.

\medskip

It remains to prove the improved estimate in the case $u\equiv1$.  In this case, we can improve the constant by avoiding
the reverse H\"older inequality. Indeed, with $a=f^*(2t)$ and $b>S^*(\gamma t)$,
$b>0$, consider instead the maximal dyadic cubes $Q_j$
satisfying
\[
 |E\cap Q_j|\geq\frac12|Q_j|,
 \qquad E=\{x:|f(x)|>a\}.
\]
These cubes cover $E$ up to a null set and satisfy
\[
 \sum_j|Q_j|\leq2|E|\leq4t.
\]
Moreover, by maximality, their dyadic parents satisfy
\[
 |E\cap Q'_j|<\frac12|Q'_j|.
\]
Hence $|m_f(Q'_j)|\leq a$, since more than half of
$Q'_j$ lies in $\{|f|\leq a\}$. Then, by \eqref{eq:meddiff},
\[
 |m_f(Q_j)|\leq a+2^{(n+1)/s}S(x),
 \qquad x\in Q_j.
\]
Set
\[
 v=1+\beta\ln\left(\frac4{1-\gamma}\right).
\]
By Lemma~\ref{lem:exp},
\[
 |\{x\in Q_j:|f(x)-m_f(Q_j)|>vS(x)\}|
 \leq\frac{1-\gamma}{4}|Q_j|.
\]

Arguing as above, we obtain
\begin{align*}
 |\{x:|f(x)|>a+(2^{(n+1)/s}+v)b\}| & \leq|\{S>b\}|+
 \frac{1-\gamma}{4}\sum_j|Q_j|\leq\gamma t+(1-\gamma)t=t.
\end{align*}
Letting $b\downarrow S^*(\gamma t)$, we conclude that
\[
 f^*(t)\leq
 c_0(n,s,\gamma)(\Ssharp f)^*(\gamma t)+f^*(2t).
\]
\end{proof}

\subsection{Sharp maximal functions and the Hardy--Littlewood maximal operator}

We next establish a quantitative variant of the classical
sharp maximal estimate of \'Alvarez and P\'erez \cite{AP}.
Here the oscillation is measured through medians of $|Tf|$,
as in the first part of this section, rather than through
$(M^{\#}(|Tf|^{s}))^{1/s}$, and all the constants are explicit.
We first recall the classical weak-type $(1,1)$
estimate for Calder\'on--Zygmund operators
(see \cite[Theorem~8.2.1]{Gfks2}), with an explicit constant.

\begin{lemma}\label{lem:weak}
If $T\in\CZO(1,A,B)$, then its weak-type $(1,1)$ norm
satisfies
\begin{equation}\label{eq:weak}
 \norm{T}_{\weak}\le L_n(A,B)
 :=(2^{n+2}+(2\sqrt n)^n)B+2n\gamma_n A,
\end{equation}
where $\gamma_n$ denotes the volume of the Euclidean
unit ball.
\end{lemma}

\begin{proof}
This is the standard argument based on the Calder\'on--Zygmund
decomposition; see \cite[Theorem~8.2.1]{Gfks2}. Keeping track of the
constants, the term $2^{n+2}B$ comes from the good part, estimated by
means of the $L^2$ bound; the term $(2\sqrt n)^nB$ from the measure of
the union of the dilated cubes $2\sqrt n\,Q_j$; and the term
$2n\gamma_nA$ from the bad part outside that union, where the
smoothness of the kernel in the second variable is used. The details
are given in Appendix~\ref{app:weak}.
\end{proof}

\begin{proposition}\label{prop:sharp}
Let $T\in\CZO(1,A,B)$ and $0<s<1$. Then, for bounded,
compactly supported $f$,
\begin{equation}\label{eq:sharp}
 \Sall(|Tf|)(x)\le C_2(s;n,A,B)Mf(x),
\end{equation}
where
\begin{equation}\label{eq:C2}
 C_2(s;n,A,B)=2^{2/s-1}
 \left[
 \frac{2^n L_n(A,B)}{(1-s)^{1/s}}
 +\sqrt{\frac n6}(2^{n+1}-1)A
 \right].
\end{equation}
\end{proposition}

\begin{proof}
Fix $x_0\in\R^n$ and a cube $Q\ni x_0$ of side length $\ell$. Decompose
$f=f_1+f_2$ with $f_1=f\1_{2Q}$, and let $c=(Tf_2)_Q$ be the average of
$Tf_2$ over $Q$. For a real-valued function $g$ and any $a\in\R$, the
median property and the subadditivity of $t\mapsto t^s$ give
\begin{equation}\label{eq:medcompare}
 \avg_Q|g-m_g(Q)|^s\le 2\avg_Q|g-a|^s.
\end{equation}
Indeed, if $m_g(Q)\ge a$, then on $\{g\ge m_g(Q)\}$ the integrand on
the left is at most $|g-a|^s$, while on the complement, which has
measure at most $|Q|/2$, it is at most $|g-a|^s+|m_g(Q)-a|^s$; and
$$
\int_Q|g-a|^s\ge|Q|\,|m_g(Q)-a|^s/2
$$
by \eqref{medianconstant}. The
case $m_g(Q)\le a$ is analogous.
Applying \eqref{eq:medcompare} to $g=|Tf|$ and $a=|c|$, and using
$\bigl||Tf|-|c|\bigr|\le|Tf_1|+|Tf_2-c|$, we obtain
\[
 \operatorname{osc}_s(Q,|Tf|)
 \le 2^{1/s}(I_1^s+I_2^s)^{1/s}
 \le 2^{2/s-1}(I_1+I_2),
\]
where $I_1=(\avg_Q|Tf_1|^s)^{1/s}$ and
$I_2=(\avg_Q|Tf_2-c|^s)^{1/s}$. Kolmogorov's inequality, which follows by
integrating the weak-type estimate of Lemma~\ref{lem:weak}, gives
\begin{equation}\label{eq:I1}
 I_1\le\frac{\norm{T}_{\weak}}{(1-s)^{1/s}}\frac{\norm{f_1}_1}{|Q|}
 \le\frac{2^n L_n(A,B)}{(1-s)^{1/s}}Mf(x_0).
\end{equation}
For the far part, Jensen's inequality and Fubini's theorem give
\begin{equation}\label{eq:I2start}
 I_2\le\int_{(2Q)^c}|f(y)|
 \frac1{|Q|^2}\int_Q\int_Q
 |K(x,y)-K(z,y)|\,dz\,dx\,dy.
\end{equation}
For $y\notin2Q$, put $d(y)=\operatorname{dist}_\infty(y,Q)\ge\ell/2$,
and subdivide the segment $[x,z]\subset Q$ into consecutive segments of
length at most $d(y)/2$. For consecutive endpoints $v,v'$ the condition
in \eqref{eq:smooth} holds, and both $|v-y|$ and $|v'-y|$ are at least
$d(y)$. Summing the resulting estimates along the segment, we get
\[
 |K(x,y)-K(z,y)|\le\frac{A|x-z|}{(2d(y))^{n+1}}.
\]
This subdivision is what allows us to use the dilation $2Q$ in every
dimension. Moreover, by the Cauchy--Schwarz inequality, the average of
$|x-z|$ over $Q\times Q$ is at most $\sqrt{n/6}\,\ell$, because the
average of $|u-v|^2$ over $[0,\ell]^2$ equals $\ell^2/6$. Since
$\{y:d(y)<v\}$ is a cube of side length $\ell+2v$ containing $x_0$,
Tonelli's theorem gives
\begin{align*}
 \int_{(2Q)^c}\frac{|f(y)|}{d(y)^{n+1}}\,dy
 &\le(n+1)Mf(x_0)\int_{\ell/2}^\infty
 \frac{(\ell+2v)^n}{v^{n+2}}\,dv
 =\frac{2^{n+1}(2^{n+1}-1)}{\ell}Mf(x_0),
\end{align*}
where the last integral is computed with the change of variables
$r=\ell/(2v)$.
Hence $I_2\le\sqrt{n/6}\,(2^{n+1}-1)A\,Mf(x_0)$. Together with
\eqref{eq:I1}, this proves \eqref{eq:sharp} after taking the supremum
over the open cubes $Q$ containing $x_0$.
\end{proof}

For the rest of the paper, we take $\gamma=1/2$ in
Corollary~\ref{cor:BK}, so that $\gamma t/2=t/4$.
We define the following explicit structural constants:
\begin{equation}\label{eq:CFconstants}
 \begin{aligned}
 \Cz(s;n,A,B)
 &=\frac{c_0(n,s,1/2)C_2(s;n,A,B)}{\ln 2},\\
 \Cw(s;n,A,B)
 &=\frac{c_w(n,s,1/2)C_2(s;n,A,B)}{\ln 2}.
 \end{aligned}
\end{equation}
Here $c_0$, $c_w$ and $C_2$ are given in
\eqref{eq:c0}, \eqref{eq:cw} and \eqref{eq:C2},
respectively. Other choices of $\gamma$ are possible
and may lead to better estimates for particular spaces.

\begin{remark}\label{rem:size}
The constants in \eqref{eq:CFconstants} depend on the auxiliary parameter
$s\in(0,1)$, and they tend to infinity both as $s\to0$ and as $s\to1$,
because of the factors $2^{(n+1)/s}$ and $8^{1/s}$ in $\beta_{n,s}$ and
of the factor $(1-s)^{-1/s}$ in $C_2$. They are explicit, but large:
for $n=1$ and $A=B=1$, a numerical evaluation shows that
$\Cz(s;1,1,1)$ and $\Cw(s;1,1,1)$ are smallest near $s=0.83$, where they
are approximately $3.0\times10^4$ and $1.9\times10^5$, respectively.
We have not tried to optimize these values. The interest of
\eqref{eq:CFconstants} lies in the explicit dependence on the structural
constants $A$ and $B$ and on the dimension.
\end{remark}

\section{Rearrangement-invariant spaces}\label{sec:ri}

We first establish the characterization of the
finiteness of the quantities defined in \eqref{eq:kintro}.

\begin{lemma}\label{lem:kappa}
Given any rearrangement-invariant Banach function space $X$, we have
$\alpha_X<1$ if and only if $\ku(\lambda)<\infty$
for some (equivalently, every) $\lambda>0$, and
$\beta_X>0$ if and only if $\kl(\lambda)<\infty$
for some (equivalently, every) $\lambda>0$.
\end{lemma}

\begin{proof}
Since $h_X$ is locally bounded on $(0,\infty)$,
the value of $\lambda$ does not affect finiteness,
so we take $\lambda=1$.
If $\alpha_X<1$, choose $a\in(\alpha_X,1)$.
By the definition of the upper Boyd index,
$h_X(t)\le C t^a$ for $t\ge1$, and $\ku<\infty$.
Conversely, if $\ku<\infty$, monotonicity of $h_X$ gives
\[
 \frac{h_X(R)}{2R}\le
 \int_R^{2R}\frac{h_X(t)}{t^2}\,dt
 \longrightarrow0
 \qquad(R\to\infty).
\]
Thus $h_X(R)<R$ for some $R>1$, which implies
$\alpha_X<1$.
Similarly, if $\beta_X>0$, choose $b\in(0,\beta_X)$.
Then $h_X(t)\le C t^b$ for $0<t\le1$, and $\kl<\infty$.
Conversely, $\kl<\infty$ implies
\[
 (\log2)h_X(r)\le
 \int_r^{2r}h_X(t)\,\frac{dt}{t}
 \longrightarrow0,
 \qquad(r\downarrow0).
\]
Hence $h_X(r)<1$ for some $0<r<1$, giving $\beta_X>0$.
\end{proof}

\begin{remark}\label{rem:kappa}
If $X=L^p$, $1<p<\infty$, we have
\[
 \ku(\lambda)=p'\lambda^{-1/p'},\qquad
 \kl(\lambda)=p\lambda^{1/p}.
\]
The same formulas hold on the Lorentz spaces
$L^{p,q}$, $1\leq q\leq\infty$, equipped with
the standard Banach norm defined using
$f^{**}=Pf^*$, since their dilation function
is again $t^{1/p}$.
They also hold for the usual rearrangement functional,
although that functional need not be a Banach norm.
At the endpoints, $\ku(\lambda)=\infty$ and
$\kl(\lambda)=\lambda$ on $L^1$, while
$\ku(\lambda)=1/\lambda$ and $\kl(\lambda)=\infty$
on $L^\infty$. For $X=L^p\cap L^q$, $1<p<q<\infty$, equipped
with the maximum norm, we have
$h_X(t)=\max\{t^{1/p},t^{1/q}\}$, and hence
$\ku=p'$ and $\kl=q$.
Taking $p=1+1/N$ and $q=N$, with $N\geq2$,
the additive bound in \eqref{eq:mainri} grows linearly in $N$,
whereas the bound obtained by combining the
Coifman--Fefferman inequality with the maximal
operator estimate grows quadratically in $N$.
\end{remark}

\begin{proposition}\label{prop:LS}
If $X$ is a rearrangement-invariant Banach function space
and $\alpha_X<1$, then
\[
 \norm{M}_{X\to X}\le m_n\ku,\qquad
 m_1=2,\quad m_n=3^n\quad (n\ge2).
\]
\end{proposition}

\begin{proof}
We use the weak-type $(1,1)$ estimate
\[
 |\{x\in\R^n:Mf(x)>\lambda\}|
 \le\frac{m_n}{\lambda}\norm{f}_1,\qquad \lambda>0,
\]
for the non-centered Hardy--Littlewood maximal operator, which is
classical. The constant $3^n$ comes from the Vitali covering lemma.
In dimension one, the constant $2$ follows from the fact that every
finite family of open intervals covering a compact set $K$ contains
a subfamily that still covers $K$ and has multiplicity at most two:
in a minimal subcover, if three intervals had a common point, one of
them would be contained in the union of the other two.
We now follow the argument of Calder\'on presented
in \cite[Theorem~1.3]{BS1979} to obtain the corresponding
rearrangement estimate. Given $f\in X$ and $t>0$, set $a=f^*(t)$ and decompose
\[
 |f|=g+h,\qquad
 g=(|f|-a)_+,\qquad h=\min(|f|,a),
\]
where $x_+=\max\{x,0\}$ for $x\in\R$, and $g\in L^1$ since $\int_0^t f^*(v)\,dv<\infty$. Since $\norm{h}_\infty\le a$, by sublinearity of $M$
we have $Mf\le Mg+a$. Taking rearrangements and
applying the weak-type $(1,1)$ estimate to $g$, we obtain
\[
 (Mf)^*(t)\le (Mg)^*(t)+a
 \le\frac{m_n}{t}\norm{g}_1+a.
\]
On the other hand, by equimeasurability and the
monotonicity of $f^*$,
\[
 \norm{g}_1=\int_0^\infty(f^*(v)-a)_+\,dv
 =\int_0^t(f^*(v)-a)\,dv.
\]
Therefore,
\[
 (Mf)^*(t)\le m_n Pf^*(t)-(m_n-1)a
 \le m_n Pf^*(t).
\]
By the Luxemburg representation theorem,
\[
 \norm{Mf}_X\le m_n\norm{Pf^*}_{\overline X}.
\]

Now, by a change of variables,
\[
 Pf^*(t)=\frac1t\int_0^t f^*(v)\,dv
 =\int_0^1 E_r f^*(t)\,dr.
\]
Thus, using Minkowski's integral inequality and the
definition of the dilation function $h_X$, we obtain
\begin{align*}
 \norm{Pf^*}_{\overline X}
 &\le\norm{f}_X\int_0^1 h_X(1/r)\,dr=\norm{f}_X\int_1^\infty\frac{h_X(v)}{v^2}\,dv
 =\ku\norm{f}_X.
\end{align*}
Since $\alpha_X<1$, Lemma~\ref{lem:kappa} guarantees
that $\ku<\infty$. Combining the preceding estimates
completes the proof.
\end{proof}

\begin{proof}[Proof of Theorem~\ref{thm:mainCF}(i)]
We may assume that $\norm{Mf}_X<\infty$,
since otherwise the first inequality is trivial.
For bounded, compactly supported $f$, the weak-type
$(1,1)$ estimate ensures that $(Tf)^*(t)\to0$ as
$t\to\infty$. Corollary~\ref{cor:BK}, applied to
$|Tf|$ with $u=1$ and $\gamma=1/2$, gives
\[
    (Tf)^*(t)\leq
    \frac{c_0(n,s,1/2)}{\ln 2}
    Q\bigl(\Ssharp(|Tf|)\bigr)^*(t/4).
\]
For every nonnegative $g\in\overline{X}$ and every
$\lambda>0$, a change of variables and Minkowski's
integral inequality yield
\[
    \norm{Qg(\cdot/\lambda)}_{\overline{X}}
    \leq \norm{g}_{\overline{X}}
    \int_1^\infty h_X(\lambda/v)\frac{dv}{v}
    =\kl(\lambda)\norm{g}_{\overline{X}}.
\]
Taking $\lambda=4$ and using
Proposition~\ref{prop:sharp} proves the first
inequality. Assume now that $\alpha_X<1$.
To prove \eqref{eq:mainri}, we use a direct
Calder\'on-type rearrangement estimate.
Write $L=L_n(A,B)$ and observe that the adjoint
$T^*$ also belongs to $\CZO(1,A,B)$, with kernel
$\overline{K(y,x)}$. Thus Lemma~\ref{lem:weak}
applies to both $T$ and $T^*$ with the same constant. For $t>0$, put $a=f^*(t)$ and decompose $f=g+h$,
where
\[
    g=\operatorname{sgn}(f)(|f|-a)_+,\qquad
    h=\operatorname{sgn}(f)\min(|f|,a).
\]
Here $\operatorname{sgn}(z)=z/|z|$ for $z\ne0$ and $\operatorname{sgn}(0)=0$.
By the weak-type $(1,1)$ estimate,
\[
    (Tg)^*(t/2)
    \leq\frac{2L}{t}\norm{g}_1
    =2L(Pf^*(t)-a).
\]
For any measurable set $E$ with $|E|=t/2$, put
$v=\operatorname{sgn}(Th)\mathbf{1}_E$.
By duality and the Hardy--Littlewood rearrangement
inequality (see \cite[Chapter~2, Section~2]{BS}),
\[
 \int_E|Th|
 =\langle Th,v\rangle
 \leq\int_0^\infty h^*(r)(T^*v)^*(r)\,dr.
\]
Since $h^*\leq a$ and $h^*\leq f^*$, the $L^2$
and weak-type $(1,1)$ estimates for $T^*$ give
\[
\begin{aligned}
    \int_E|Th|
    &\leq a\sqrt{t}\norm{T^*v}_2
    +L\norm{v}_1\int_t^\infty\frac{f^*(r)}{r}\,dr\leq\frac{aBt}{\sqrt{2}}
    +\frac{Lt}{2}Qf^*(t).
\end{aligned}
\]
Taking the supremum over such sets $E$ and using
$(Th)^*\leq(Th)^{**}$, we obtain
\[
    (Th)^*(t/2)
    \leq\sqrt{2}Ba+LQf^*(t).
\]
Combining the estimates for $Tg$ and $Th$ and
using $\sqrt{2}B\leq2L$, we conclude that
\[
\begin{aligned}
    (Tf)^*(t)
    &\leq(Tg)^*(t/2)+(Th)^*(t/2)\\
    &\leq L\bigl(2Pf^*(t)+Qf^*(t)\bigr).
\end{aligned}
\]
By the Luxemburg representation theorem and the
preceding estimates for $P$ and $Q$ (the latter
with $\lambda=1$), we obtain
\[
    \norm{Tf}_X
    \leq L_n(A,B)\bigl(2\ku+\kl \bigr)\norm{f}_X.
\]

To justify the extension when both Boyd indices
are nontrivial, choose $1<p_0<p_1<\infty$ such that
\[
    1/p_1<\beta_X\leq\alpha_X<1/p_0.
\]
By Boyd's interpolation theorem, $X$ is an
intermediate space for $(L^{p_0},L^{p_1})$; see
\cite{BS}. The usual $L^p$ boundedness of $T$ gives
a consistent extension to $L^{p_0}+L^{p_1}$, which
defines its canonical action on $X$. If $f\in X$,
the bounded, compactly supported truncations
\[
    f_N=f\mathbf{1}_{\{|x|\leq N,\ |f|\leq N\}}
\]
converge to $f$ in this sum space and satisfy
$\norm{f_N}_X\leq\norm{f}_X$.
Hence $Tf_N\to Tf$ locally in measure; taking an
almost everywhere convergent subsequence and using
the Fatou property of $X$ gives \eqref{eq:mainri}
with the same constant. The extension agrees with
the original $L^2$ operator on $X\cap L^2$, by the
same truncation argument.
\end{proof}

\begin{remark}\label{rem:rioptimal}
For $X=L^p$, the dependence on the space in
Theorem~\ref{thm:mainCF}(i) has the correct order. Indeed,
$\kl(4)=p\,4^{1/p}$. On the other hand, let $H$ be the Hilbert transform
on $\R$, with kernel $1/(\pi(x-y))$, and let $f=\1_{(0,1)}$. Since
$|Hf(-t)|\ge\pi^{-1}\log(1/t)$ for $0<t<1$, we have
$|\{|Hf|>\lambda\}|\ge e^{-\pi\lambda}$, and the choice
$\lambda=p/\pi$ gives $\norm{Hf}_{L^p}\ge p/(\pi e)$. Moreover,
$Mf=1$ on $(0,1)$, $Mf(x)=1/x$ for $x\ge1$ and $Mf(x)=1/(1-x)$ for
$x\le0$, so that
\[
 \norm{Mf}_{L^p}=\left(\frac{p+1}{p-1}\right)^{1/p}\le\sqrt3,
 \qquad p\ge2.
\]
Hence the constant in the Coifman--Fefferman inequality on $L^p$ grows
at least linearly in $p$ as $p\to\infty$. Similarly, in
\eqref{eq:mainri} we have $2\ku+\kl=2p'+p$, which is comparable to
$\max(p,p')$, the order of the norm of the Hilbert transform on $L^p$.
\end{remark}

\section{Weighted Lorentz spaces}\label{sec:weighted}

The boundedness of Calder\'on--Zygmund operators on $\Lambda_u^r(w)$ was studied by Carro, Li, Soria and Sun \cite{CLSS}. In particular, for $1<r<\infty$ they obtained sufficient conditions in terms of the boundedness of the maximal operator and the classes $A_\infty$ and $B_\infty^*$. We make the Coifman--Fefferman step quantitative.

\begin{lemma}\label{lem:Q}
Let $0< r<\infty$ and $w\in B_\infty^*$. If $g$ is nonnegative and decreasing on $(0,\infty)$, then
\[
 \norm{Qg}_{L^r(w)}\le c_r[w]_{B_\infty^*}\norm g_{L^r(w)},
\]
where $c_r$ is as in Theorem~\ref{thm:mainCF}.
\end{lemma}
\begin{proof}
First let $g$ be bounded and supported in $(0,N)$,
and put $G_\varepsilon(t)=Qg(\max(t,\varepsilon))$.
For $r>1$, integration by parts gives
\[
\int_0^\infty G_\varepsilon^r w
=
r\int_\varepsilon^\infty
G_\varepsilon^{r-1}g\frac{W(t)}{t}\,dt
\leq
r\int_0^\infty
G_\varepsilon^{r-1}g\frac{W(t)}{t}\,dt.
\]
The product $G_\varepsilon^{r-1}g$ is decreasing.
By the definition of $[w]_{B_\infty^*}$ and the
elementary comparison of integrals of decreasing
functions from their distribution functions
(Hardy's lemma; see \cite[Chapter~2, Proposition~3.6]{BS}),
\[
 \int_0^\infty G_\varepsilon^r w
 \le r[w]_{B_\infty^*}
 \int_0^\infty G_\varepsilon^{r-1}g w.
\]
All norms are finite for fixed $\varepsilon$.
H\"older's inequality gives the assertion for
$G_\epsilon$ and then, by monotone convergence,
for $Qg$. The case $r=1$ follows directly by
Tonelli's theorem and Hardy's lemma.
Monotone approximation of $g$ by bounded decreasing
functions supported in finite intervals completes
the proof for $r\geq 1$. For $0<r<1$, set $A=[w]_{B_\infty^*}$ and let
$\lambda>1$. Taking $h=\lambda A$, we have
\[
hW(te^{-h})
\leq \int_{te^{-h}}^t \frac{W(s)}{s}\,ds
\leq AW(t).
\]
Iterating this inequality gives
\[
W(te^{-kh})\leq \lambda^{-k}W(t),
\qquad k\geq 0.
\]
Since $g$ is nonnegative and nonincreasing,
\[
Qg(t)\leq h\sum_{k=0}^\infty g(te^{kh}).
\]
By subadditivity of the function $x\mapsto x^r$
and the layer-cake representation,
\begin{align*}
\|Qg\|_{L^r(w)}^r
&\leq h^r\sum_{k=0}^\infty
\int_0^\infty g(te^{kh})^r w(t)\,dt\\
&\leq h^r\sum_{k=0}^\infty
\lambda^{-k}\|g\|_{L^r(w)}^r=\frac{(\lambda A)^r}{1-\lambda^{-1}}
\|g\|_{L^r(w)}^r.
\end{align*}
Choosing $\lambda=1+1/r$, we obtain
\[
\|Qg\|_{L^r(w)}
\leq \frac{(1+r)^{1+1/r}}{r}
[w]_{B_\infty^*}\|g\|_{L^r(w)}.
\]
\end{proof}

\begin{proof}[Proof of Theorem~\ref{thm:mainCF}(ii)]
Let $f$ be bounded and compactly supported. The size
estimate for $K$ implies $|Tf(x)|=O(|x|^{-n})$ at infinity.
Thus $u\{|Tf|>\lambda\}<\infty$ for every $\lambda>0$
by local integrability of $u$, and $(Tf)_u^*(t)\to0$
as $t\to\infty$. Put $g=(\Ssharp(|Tf|))_u^*$ and apply
Corollary~\ref{cor:BK} with $\gamma=1/2$:
\[
 \norm{Tf}_{\Lambda_u^r(w)}
 \le\frac{c_w(n,s,1/2)}{\ln 2}[u]_{A_\infty}
 \norm{Qg(\cdot/4)}_{L^r(w)}.
\]
For a decreasing function $G\ge0$, the layer-cake
formula and doubling of $W$ give
\[
 \int_0^\infty G(t/4)^r w(t)\,dt
 =r\int_0^\infty \lambda^{r-1}W(4d_G(\lambda))\,d\lambda
 \le[W]_{\Delta_2}^2\int_0^\infty G(t)^r w(t)\,dt,
\]
where $d_G$ is the Lebesgue distribution function on
$(0,\infty)$. Applying this with $G=Qg$, followed by
Lemma~\ref{lem:Q} and Proposition~\ref{prop:sharp},
proves \eqref{eq:mainweighted}.
Assume now that $M$ is bounded on $\Lambda_u^r(w)$.
Since $w\in B_\infty^*$ implies $W(t)\to\infty$ as
$t\to\infty$, the layer-cake formula and dominated
convergence show that the truncations
$f_N=f\1_{\{|x|\le N,\ |f|\le N\}}$
converge to $f$ in the Lorentz quasi-norm.
Thus, by \eqref{eq:mainweighted} and completeness,
$T$ admits a unique continuous extension.
Passing to an almost everywhere convergent subsequence
of $Tf_N$ and using $Mf_N\le Mf$, the Fatou property
gives \eqref{eq:mainweighted} for the extended operator
with the same constant.
Agreement with the original $L^2$ operator on the
intersection follows by simultaneous truncation.  
\end{proof}

\begin{remark}
For $r>1$, the class $B_r(u)$ used in \cite{CLSS} consists of the weights $w$ for which there exist $0<a<r$ and $C>0$ such that
\[
 \frac{W(u(\bigcup_j Q_j))}{W(u(\bigcup_j E_j))}\le C\max_j\left(\frac{|Q_j|}{|E_j|}\right)^a
\]
for all finite families of cubes $Q_j$ and measurable subsets $E_j\subset Q_j$ of positive measure. This condition is equivalent to the boundedness of $M$ on $\Lambda_u^r(w)$ and implies doubling of $W$; see \cite{CRS,CLSS}. Hence the preceding estimate gives a quantitative version of the Coifman--Fefferman step in their argument.
\end{remark}

\subsection{The case of \texorpdfstring{$L^{p,q}(u)$}{weighted classical Lorentz spaces}}
Let $1<p<\infty$ and $1\le q<\infty$. For $w_{p,q}(t)=t^{q/p-1}$,
\[
 W_{p,q}(t)=\frac pq t^{q/p},\qquad [W_{p,q}]_{\Delta_2}=2^{q/p},\qquad [w_{p,q}]_{B_\infty^*}=\frac pq.
\]
Thus Theorem~\ref{thm:mainCF}(ii) immediately gives the following result.
\begin{corollary}\label{cor:LorentzCF}
If $T\in\CZO(1,A,B)$, $u\in A_\infty$,
$1<p<\infty$ and $1\leq q\leq\infty$, then
for every bounded, compactly supported $f$
and every $0<s<1$
\[
 \norm{Tf}_{L^{p,q}(u)}\le \Cw(s;n,A,B)\,p4^{1/p}[u]_{A_\infty}\norm{Mf}_{L^{p,q}(u)}.
\]
\end{corollary}

\begin{proof}
The case $q<\infty$ follows from Theorem~\ref{thm:mainCF}(ii)
by the preceding computation.
For $q=\infty$, set
$g=(M_s^{\#,d}(|Tf|))_u^*$.
Since $g$ is decreasing, we have
\[
 Qg(t/4)
 \leq \|g\|_{L^{p,\infty}(0,\infty)}
 \int_{t/4}^\infty v^{-1/p}\frac{dv}{v}
 =p4^{1/p}t^{-1/p}
 \|g\|_{L^{p,\infty}(0,\infty)}.
\]
The result follows from Corollary~\ref{cor:BK}
and Proposition~\ref{prop:sharp}.
\end{proof}
\begin{proposition}\label{prop:CFsharp}
Let $H$ denote the Hilbert transform with kernel
$1/(\pi(x-y))$, and let $1<p<\infty$ and $1\le q\le\infty$.
For $0<\varepsilon\le 1/2$, set
\[
 u_\varepsilon(x)=|x|^{-1+\varepsilon},
 \qquad f=\mathbf{1}_{(0,1)}.
\]
Then $u_\varepsilon\in A_1$ and
\[
 \frac{\|Hf\|_{L^{p,q}(u_\varepsilon)}}
      {\|Mf\|_{L^{p,q}(u_\varepsilon)}}
 \geq c\,p[u_\varepsilon]_{A_\infty},
\]
where $c=(8\sqrt{2}\pi e)^{-1}$ is independent of
$p$, $q$ and $\varepsilon$.
In particular, the dependence on $p$ and
$[u]_{A_\infty}$ in Corollary~\ref{cor:LorentzCF} is optimal in order, uniformly in $q$.
\end{proposition}

\begin{proof}
An elementary calculation over intervals gives
$Mu_\varepsilon\le 2u_\varepsilon/\varepsilon$.
Moreover, taking $I=(0,1)$, we have
$M(u_\varepsilon\mathbf{1}_I)(x)
\ge u_\varepsilon(x)/\varepsilon$ for $x\in I$.
Consequently,
\[
 \varepsilon^{-1}\le [u_\varepsilon]_{A_\infty}
 \le 2\varepsilon^{-1}.
\]
For $0<t<1$,
\[
 |Hf(-t)|=\frac1\pi\log\frac{1+t}{t}
 \ge \frac1\pi\log\frac1t.
\]
Hence
\[
 d_{Hf}^{u_\varepsilon}(\lambda)
 \ge \varepsilon^{-1}e^{-\pi\varepsilon\lambda}.
\]
Using the estimate
\[
 \norm{g}_{L^{p,q}(u)}
 \geq (p/q)^{1/q}\lambda d_g^u(\lambda)^{1/p},
\]
which follows by comparison with
$\lambda\mathbf{1}_{\{|g|>\lambda\}}$,
and taking $g=Hf$ and $\lambda=p/(\pi\varepsilon)$,
we obtain
\[
 \norm{Hf}_{L^{p,q}(u_\varepsilon)}
 \geq (p/q)^{1/q}\varepsilon^{-1/p}
 \frac{p}{\pi e\varepsilon}.
\]
On the other hand, $Mf\le 1$ and
$Mf(x)\le 2/|x|$ for $|x|\ge 2$. Thus
\[
 d_{Mf}^{u_\varepsilon}(\lambda)
 \le \frac{2^{1+\varepsilon}}{\varepsilon}
       \lambda^{-\varepsilon},
 \qquad 0<\lambda<1.
\]
The layer-cake formula then gives
\[
 \|Mf\|_{L^{p,q}(u_\varepsilon)}
 \le (p/q)^{1/q}\varepsilon^{-1/p}
 2^{(1+\varepsilon)/p}(1-\varepsilon/p)^{-1/q}.
\]
Combining these estimates and using
$p>1$, $q\ge 1$ and $\varepsilon\le 1/2$ yields
the asserted lower bound.
For $q=\infty$, the same distribution estimates give
\[
 \|Hf\|_{L^{p,\infty}(u_\varepsilon)}
 \geq \varepsilon^{-1/p}\frac{p}{\pi e\varepsilon},
 \qquad
 \|Mf\|_{L^{p,\infty}(u_\varepsilon)}
 \leq \varepsilon^{-1/p}2^{(1+\varepsilon)/p},
\]
which yield the same lower bound.
\end{proof}

The sharp mixed $A_p$--$A_\infty$ estimates of
Accomazzo, Duoandikoetxea, Nieraeth, Ombrosi and
P\'erez \cite[Corollary~2.2]{Accomazzo} state that,
for $u\in A_p$ and $\sigma=u^{1-p'}$,
\begin{equation}\label{eq:ADNOP}
 \norm{M}_{L^{p,q}(u)\to L^{p,q}(u)}
 \le C_{q,n}(p')^{1/\min(p,q)}
 [u]_{A_p}^{1/p}
 [\sigma]_{A_\infty}^{1/\min(p,q)}.
\end{equation}
Together with Corollary~\ref{cor:LorentzCF},
this gives a bound for $T$ in arbitrary dimension.
For $n=1$, we make the constant in \eqref{eq:ADNOP}
explicit.

\begin{remark}
For $0<q<1$, Theorem~1.1(ii) also yields the
Coifman--Fefferman inequality in Corollary~\ref{cor:LorentzCF},
up to an additional factor depending only on $q$.
The proof of Proposition~5.4 shows that the
dependence on $p$ and $[u]_{A_\infty}$ is also
optimal in order in this range, for each fixed $q$.
\end{remark}

\begin{proposition}\label{prop:max1}
Let $1<p<\infty$, $1\le q<\infty$, and let $u\in A_p$
on $\R$. With $\sigma=u^{1-p'}$,
\[
 \norm{M}_{L^{p,q}(u)\to L^{p,q}(u)}
 \le 4(4ep')^{1/\min(p,q)} 
 [u]_{A_p}^{1/p}[\sigma]_{A_\infty}^{1/\min(p,q)}.
\]
\end{proposition}

\begin{proof}
We follow the argument in \cite[Theorem~2.1]{Accomazzo},
keeping track of the numerical constants in the
one-dimensional case. Choose conjugate exponents $\rho,\rho'$ by
\[
 \rho'=4p'[\sigma]_{A_\infty},
\]
so that $1<\rho<p$, and put $a=p/\rho>1$. The quantitative openness of $A_p$ (see
\cite[Corollary~1.3]{Accomazzo} and
\cite[Theorem~2.3]{HPR}) gives $u\in A_a$ with
\[
 [u]_{A_a}\le 2^{p-1}[u]_{A_p}.
\]
Using the finite interval covering of multiplicity
at most two from
the proof of Proposition~\ref{prop:LS},
we obtain the weak-type estimate
\[
 K:=\norm{M}_{L^a(u)\to L^{a,\infty}(u)}
 \le (2[u]_{A_a})^{1/a}.
\]
Indeed, for every compact subset $E$ of
$\{x\in\R:Mf(x)>\lambda\}$, we can select such a
covering $\{I_j\}_j$ with
$\lambda<\avg_{I_j}|f|$.
By H\"older's inequality and the definition of
the $A_a$ class,
\[
 \lambda^a u(I_j)
 \le [u]_{A_a}\int_{I_j}|f(y)|^a u(y)\,dy.
\]
Summing over $j$ and using the multiplicity of the
covering, we obtain
\[
 \lambda^a u(E)
 \le 2[u]_{A_a}\norm{f}_{L^a(u)}^a,
\]
which, by inner regularity, proves the asserted
weak-type estimate. Writing $N=K^{1/\rho}$, we have
\[
 N\le(2[u]_{A_a})^{1/p}
 \le(2^p[u]_{A_p})^{1/p}
 =2[u]_{A_p}^{1/p}.
\]
We first assume that $f$ is bounded and compactly
supported. By the layer-cake formula,
\[
 \norm{f}_{L^{p,q}(u)}^q
 =p\int_0^\infty
 \lambda^q d_f^u(\lambda)^{q/p}
 \frac{d\lambda}{\lambda}.
\]
For $\lambda>0$, split $|f|$ into the parts on
$\{|f|>\lambda\}$ and its complement.
Since
\[
 M\big(|f|\1_{\{|f|\le\lambda\}}\big)\le\lambda,
\]
the weak-type estimate gives
\[
 d_{Mf}^u(2\lambda)
 \le \frac{K^a}{\lambda^a}
 \int_{\{|f|>\lambda\}}|f(y)|^a u(y)\,dy.
\]
Notice that $K^a=N^p$. Writing
$d(\lambda)=d_f^u(\lambda)$ and by the layer-cake
formula, we obtain
\begin{equation}\label{eq:distM}
 \lambda^p d_{Mf}^u(2\lambda)
 \le N^p\left[
 \lambda^p d(\lambda)
 +a\lambda^{p-a}
 \int_\lambda^\infty v^{a-1}d(v)\,dv
 \right].
\end{equation}

We distinguish two cases.

\noindent
\textit{Case $p\le q$.}
By Minkowski's integral inequality in
$L^{q/p}(d\lambda/\lambda)$, with the change of
variables $v=z\lambda$, we have
\begin{align*}
\left\|
 a\lambda^{p-a}
 \int_\lambda^\infty v^{a-1}d(v)\,dv
 \right\|_{L^{q/p}(d\lambda/\lambda)}
 & \le a\int_1^\infty z^{a-p}\,\frac{dz}{z}
 \left\|\lambda^p d(\lambda)
 \right\|_{L^{q/p}(d\lambda/\lambda)}
 \\&=
 (\rho'-1)
 \left\|\lambda^p d(\lambda)
 \right\|_{L^{q/p}(d\lambda/\lambda)},
\end{align*}
where we have used
\[
 \frac{a}{p-a}=\rho'-1.
\]
Consequently, by \eqref{eq:distM},
\[
 \norm{Mf}_{L^{p,q}(u)}
 \le 2N(\rho')^{1/p}
 \norm{f}_{L^{p,q}(u)}.
\]
Using the estimates for $N$ and $\rho'$, we obtain
\[
 \norm{Mf}_{L^{p,q}(u)}
 \le 4(4p')^{1/p}
 [u]_{A_p}^{1/p}[\sigma]_{A_\infty}^{1/p}
 \norm{f}_{L^{p,q}(u)}.
\]
\noindent
\textit{Case $1\le q\le p$.}
Let $b>1$. Decomposing the set $\{|f|>\lambda\}$
according to the levels $b^k\lambda$, we obtain
\begin{align*}
 \int_{\{|f|>\lambda\}}|f(y)|^a u(y)\,dy
 &\le \sum_{k\ge0}
 (b^{k+1}\lambda)^a d(b^k\lambda) =b^a\sum_{k\ge0}
 (b^k\lambda)^a d(b^k\lambda).
\end{align*}
Thus, by the weak-type estimate,
\[
 \lambda^p d_{Mf}^u(2\lambda)
 \le N^p b^a
 \sum_{k\ge0}
 b^{-k(p-a)}(b^k\lambda)^p d(b^k\lambda).
\]
Since $q/p\le1$, raising both sides to the power
$q/p$ and using subadditivity gives
\[
 \lambda^q d_{Mf}^u(2\lambda)^{q/p}
 \le N^q b^{q/\rho}
 \sum_{k\ge0}
 b^{-kq/\rho'}
 (b^k\lambda)^q d(b^k\lambda)^{q/p}.
\]
Integrating with respect to $d\lambda/\lambda$
and changing variables in each term, we obtain
\begin{align*}
 \norm{Mf}_{L^{p,q}(u)}^q
 &\le (2N)^q b^{q/\rho}
 \sum_{k\ge0}b^{-kq/\rho'}
 \norm{f}_{L^{p,q}(u)}^q\\
 &= (2N)^q
 \frac{b^{q/\rho}}{1-b^{-q/\rho'}}
 \norm{f}_{L^{p,q}(u)}^q.
\end{align*}
Taking $b=e^{1/q}$ and using $e^x-1\ge x$
for $x>0$, we have
\[
 \frac{b^{q/\rho}}{1-b^{-q/\rho'}}
 =\frac{e^{1/\rho}}{1-e^{-1/\rho'}}
 =\frac{e}{e^{1/\rho'}-1}
 \le e\rho'.
\]
Hence
\[
 \norm{Mf}_{L^{p,q}(u)}
 \le 2N(e\rho')^{1/q}
 \norm{f}_{L^{p,q}(u)}.
\]
Using again the estimates for $N$ and $\rho'$,
we obtain
\[
 \norm{Mf}_{L^{p,q}(u)}
 \le 4e^{1/q}(4p')^{1/q}
 [u]_{A_p}^{1/p}[\sigma]_{A_\infty}^{1/q}
 \norm{f}_{L^{p,q}(u)}.
\]
Combining both cases, we obtain the uniform estimate
\[
\norm{Mf}_{L^{p,q}(u)}
\le 4(4ep')^{1/\min(p,q)}
[u]_{A_p}^{1/p}
[\sigma]_{A_\infty}^{1/\min(p,q)}
\norm{f}_{L^{p,q}(u)}.
\]

The general case follows by monotone approximation
of $|f|$ by bounded, compactly supported functions
and the Fatou property of the Lorentz functional.
\end{proof}

\begin{corollary}\label{cor:explicitT}
Let $T\in\CZO(1,A,B)$ on $\R$, $1<p<\infty$,
$1\le q<\infty$ and $u\in A_p$.
Then, for every $0<s<1$,
\begin{align*}
 \norm{T}_{L^{p,q}(u)\to L^{p,q}(u)}
 &\le 4\,\Cw(s;1,A,B)\,p4^{1/p}
 (4e p')^{1/\min(p,q)}\, 
 [u]_{A_p}^{1/p}
 [\sigma]_{A_\infty}^{1/\min(p,q)}
 [u]_{A_\infty},
\end{align*}
where $\sigma=u^{1-p'}$.
\end{corollary}

\begin{proof}
The result follows from Corollary~\ref{cor:LorentzCF},
Proposition~\ref{prop:max1} and the extension statement
of Theorem~\ref{thm:mainCF}(ii).
\end{proof}

The estimate in Corollary~\ref{cor:explicitT} is not
sharp with respect to the classes of weights.
This is already apparent when $q=p$, since the
corresponding space is $L^p(u)$ and sharper mixed
estimates for Calder\'on--Zygmund operators are known;
see, for instance, \cite{HP}. Moreover, quantitative weighted bounds in which the dependence
on the operator is expressed through its structural constants are also
available in that setting; see \cite{HRT}. The purpose of the
Coifman--Fefferman approach here is different: it reduces the problem to
the maximal operator under the sole assumption $u\in A_\infty$, which
allows us to treat the spaces $\Lambda_u^r(w)$ and, in $L^{p,q}(u)$, to
obtain bounds in which all numerical constants are explicit.

\begin{remark}\label{rem:interp}
Combining quantitative versions of the openness of
the $A_p$ classes with weighted estimates for
Calderón--Zygmund operators and real interpolation
also yields quantitative bounds on $L^{p,q}(u)$
for $u\in A_p$.
The distinctive feature of our approach is that these
bounds arise from a quantitative Coifman--Fefferman
inequality, which holds under the weaker assumption
$u\in A_\infty$ and extends to the more general
spaces $\Lambda_u^r(w)$. 
\end{remark}

\section{Wavelet kernels and unconditionality}\label{sec:wavelets}

\subsection{Kernel estimates}\label{sec:kernel}

In this subsection we obtain explicit structural constants for the
Calder\'on--Zygmund operators associated with the wavelet sign-change
operators. We first establish the following technical lemma, which
will be used to estimate the kernel and its partial derivatives.
It plays the role of Notes~4 and~5 to Chapter~9 of
\cite{Daubechies}, with explicit constants.

\begin{lemma}\label{lem:lattice}
Let $m>1$ and consider
\[
 S_j(x,y)=\sum_{k\in\Z}
 \frac{1}{(1+|2^{-j}x-k|)^m(1+|2^{-j}y-k|)^m}.
\]
Then, for every $j\in\Z$,
\begin{equation}\label{eq:Sj1}
 S_j(x,y)\le 1+\frac{2}{m-1},
\end{equation}
and
\begin{equation}\label{eq:Sj2}
 S_j(x,y)\le
 \left(2+\frac{4}{m-1}\right)
 \frac{1}{(1+2^{-j}|x-y|/2)^m}.
\end{equation}
\end{lemma}

\begin{proof}
Let $z\in\R$ and let $k_0$ be an integer closest to $z$. For $k\ne k_0$,
the function $t\mapsto(1+|z-t|)^{-m}$ is convex on
$I_k=[k-1/2,k+1/2]$, so its value at $k$ is at most its integral over
$I_k$. Since the term with $k=k_0$ is at most one, we obtain
\begin{equation}\label{eq:lattice}
 \sum_{k\in\Z}\frac{1}{(1+|z-k|)^m}
 \le 1+\int_{\R}\frac{dt}{(1+|z-t|)^m}
 =1+\frac{2}{m-1}.
\end{equation}
This gives \eqref{eq:Sj1}, since each factor in the definition of
$S_j(x,y)$ is bounded by one. To prove \eqref{eq:Sj2}, set $X=2^{-j}x$,
$Y=2^{-j}y$ and $a=|X-Y|/2$. For every $k\in\Z$ we have
$\max\{|X-k|,|Y-k|\}\ge a$, and consequently
\[
 \frac{1}{(1+|X-k|)^m(1+|Y-k|)^m}
 \le \frac{1}{(1+a)^m}
 \left(
 \frac{1}{(1+|X-k|)^m}
 +\frac{1}{(1+|Y-k|)^m}
 \right).
\]
Summing over $k\in\Z$ and applying \eqref{eq:lattice} to both terms
gives \eqref{eq:Sj2}.
\end{proof}

\begin{proposition}\label{prop:kernel}
Under the assumptions of Theorem~\ref{thm:mainwavelets},
the operators $M_\varepsilon$ belong to the class
$\CZO(1,A_\psi,1)$ for every choice of signs, where
$A_\psi$ is given by \eqref{eq:Apsi}.
\end{proposition}

\begin{proof}
\noindent\textbf{Step 1: $L^2$-boundedness.}
Since $M_\varepsilon$ only changes the signs of the
coefficients with respect to an orthonormal basis,
$\norm{M_\varepsilon f}_2=\norm{f}_2$; see
\cite[Section~9.1]{Daubechies}.
Thus, $B=1$. For $x\ne y$, consider the kernel
\[
 K_\varepsilon(x,y)=
 \sum_{j,k\in\Z}\varepsilon_{j,k}
 \psi_{j,k}(x)\overline{\psi_{j,k}(y)}.
\]
We will show that this series converges absolutely
away from the diagonal and defines a standard kernel
with structural constant independent of $\varepsilon$.

\medskip
\noindent\textbf{Step 2: Size and derivative estimates for the kernel.}
Let $m=2+2\eta>2$ and, for simplicity, write $K$ instead
of $K_\varepsilon$. By the decay assumptions on $\psi$
and $\psi'$,
\[
 |\psi_{j,k}(x)|\le
 \frac{c_\eta 2^{-j/2}}{(1+|2^{-j}x-k|)^m},
 \qquad
 |\psi'_{j,k}(x)|\le
 \frac{c_\eta 2^{-3j/2}}{(1+|2^{-j}x-k|)^m}.
\]
Consequently,
\[
 \sum_{j,k\in\Z}|\psi_{j,k}(x)\psi_{j,k}(y)|
 \le c_\eta^2\sum_{j\in\Z}2^{-j}S_j(x,y),
\]
and the series obtained by differentiating the kernel
term by term in either variable are dominated in
absolute value by
\[
 c_\eta^2\sum_{j\in\Z}2^{-2j}S_j(x,y).
\]

In order to estimate both series simultaneously, we
consider
\[
 \sum_{j\in\Z}2^{-rj}S_j(x,y),\qquad r\in\{1,2\}.
\]
Set $d=|x-y|$ and choose $j_0\in\Z$ such that
$
 2^{j_0}\le d<2^{j_0+1}.
$
We split the sum into the ranges $j\ge j_0$ and $j<j_0$.

\smallskip
\noindent\textit{Case $j\ge j_0$.}
By the first estimate of the preceding lemma,
\begin{align*}
 \sum_{j\ge j_0}2^{-rj}S_j(x,y)
 &\le\left(1+\frac{2}{m-1}\right)
 \sum_{j\ge j_0}2^{-rj}\\
 &=\left(1+\frac{2}{m-1}\right)
 \frac{2^{-rj_0}}{1-2^{-r}} \le\frac{3\cdot 2^r}{1-2^{-r}}\frac{1}{d^r},
\end{align*}
where we have used that $m>2$ and $d<2^{j_0+1}$.

\smallskip
\noindent\textit{Case $j<j_0$.}
By the second estimate of the preceding lemma and
the inequality $1+2^{-j}d/2\ge 2^{-j}d/2$, we have
\[
 \sum_{j<j_0}2^{-rj}S_j(x,y)
 \le\left(2+\frac{4}{m-1}\right)
 \frac{2^m}{d^m}\sum_{j<j_0}2^{j(m-r)}.
\]
Since $m-r>0$, the geometric series converges and
\[
 \sum_{j<j_0}2^{j(m-r)}
 =\frac{2^{(j_0-1)(m-r)}}{1-2^{-(m-r)}}.
\]
Using $2^{j_0}\le d$ and $m>2$, we obtain
\[
 \sum_{j<j_0}2^{-rj}S_j(x,y)
 \le\frac{6\cdot 2^r}{1-2^{-(m-r)}}\frac{1}{d^r}.
\]
Moreover, since $m-r\ge 2\eta$ for $r\in\{1,2\}$,
\[
 \frac{1}{1-2^{-(m-r)}}\le\frac{1}{1-4^{-\eta}}.
\]
Combining the estimates for both ranges yields
\[
 \sum_{j\in\Z}2^{-rj}S_j(x,y)
 \le\left(
 \frac{3\cdot 2^r}{1-2^{-r}}
 +\frac{6\cdot 2^r}{1-4^{-\eta}}
 \right)\frac{1}{d^r}.
\]

For $r=1$ this is the argument of
\cite[Lemma~9.1.5]{Daubechies}. For $r=2$, the convergence of the
series over $j<j_0$ uses that $m>2$; see Remark~\ref{rem:decay}.

Taking $r=1$, we conclude that the kernel series
converges absolutely away from the diagonal and that
\begin{equation}\label{eq:wavelet-size}
 |K(x,y)|\le
 \sum_{j,k\in\Z}|\psi_{j,k}(x)\psi_{j,k}(y)|
 \le 12\left(1+\frac{1}{1-4^{-\eta}}\right)
 \frac{c_\eta^2}{|x-y|}.
\end{equation}

The preceding estimates also give local uniform
convergence of the kernel series and of the series
of its first partial derivatives away from the diagonal.
Indeed, the tails in $j$ are uniformly controlled on
compact subsets away from the diagonal, while for each
fixed $j$ the tails in $k$ are uniformly summable on
compact sets. Consequently, $K$ is continuously
differentiable away from the diagonal, and taking $r=2$
we obtain
\[
 |\partial_x K(x,y)|,\ |\partial_y K(x,y)|
 \le\left(16+\frac{24}{1-4^{-\eta}}\right)
 \frac{c_\eta^2}{|x-y|^2}.
\]

\medskip
\noindent\textbf{Step 3: Structural constants.}
Set
\[
 D_\psi=
 \left(16+\frac{24}{1-4^{-\eta}}\right)c_\eta^2.
\]
Suppose that
$
 |x-z|\leq \frac12\max(|x-y|,|z-y|).
$
Then $x$ and $z$ lie on the same side of $y$.
By the preceding derivative estimate,
\[
 |K(x,y)-K(z,y)|
 \leq D_\psi
 \left|\int_x^z\frac{dv}{|v-y|^2}\right|
 =D_\psi\frac{|x-z|}{|x-y||z-y|}.
\]
Moreover, the above condition implies
\[
 \frac12\leq\frac{|x-y|}{|z-y|}\leq2,
\]
and therefore
\[
 \frac{(|x-y|+|z-y|)^2}{|x-y||z-y|}
 \leq\frac92.
\]
The smoothness estimate in the second variable
follows in the same way. Combining these estimates
with the size estimate \eqref{eq:wavelet-size}, we may take
\[
 A_\psi=\frac92D_\psi
 =\left(72+\frac{108}{1-4^{-\eta}}\right)c_\eta^2,
\]
independently of the choice of signs.

\medskip
\noindent\textbf{Step 4: Integral representation.}
Let $f\in L^2(\R)$ be compactly supported. The partial
sums defining $M_\varepsilon f$ converge in $L^2(\R)$, hence almost
everywhere along a subsequence. For $x\notin\operatorname{supp}f$,
the absolute kernel estimate \eqref{eq:wavelet-size} and the
dominated convergence theorem give
$M_\varepsilon f(x)=\int_\R K_\varepsilon(x,y)f(y)\,dy$.
This completes the proof that
$M_\varepsilon\in\CZO(1,A_\psi,1)$.
\end{proof}

\begin{remark}\label{rem:decay}
The decay assumption \eqref{eq:decay} is stronger than the one in
\cite[(9.1.13)]{Daubechies}, where $\psi$ and $\psi'$ are assumed to decay
like $(1+|x|)^{-1-\epsilon}$ for some $\epsilon>0$. The reason is the
estimate for the derivatives of the kernel. With decay exponent $m$, the
argument in Step~2 bounds the contribution of the scales $j<j_0$ by a
multiple of
\[
 |x-y|^{-m}\sum_{j<j_0}2^{j(m-r)},\qquad r\in\{1,2\},
\]
which is finite only if $m>r$. Thus the size estimate requires $m>1$,
whereas the derivative estimate requires $m>2$.
\end{remark}

\subsection{Wavelet expansions and unconditionality}\label{sec:basis}

Proposition~\ref{prop:kernel} together with
Theorem~\ref{thm:mainCF} gives the sign-change estimates
in parts (i) and (ii) of Theorem~\ref{thm:mainwavelets},
while the estimate in part (iii) follows by applying
Corollary~\ref{cor:explicitT} to $T=M_\varepsilon$.
To complete the proof, it remains to establish the
unconditional basis property. For compactly supported Daubechies wavelets,
Lemari\'e-Rieusset \cite[p.~127]{Lemarie} uses the
uniform approximation of compactly supported continuous
functions by the multiresolution projections, whose
supports remain in a fixed compact set. We follow a
similar approach, replacing the compact support of the
wavelets by a suitable decay estimate for the wavelet
expansions.
The argument only uses the boundedness of the maximal
operator and the dominated convergence theorem in the underlying space,
so we state it in that generality.

\begin{proposition}\label{prop:basis}
Let $\psi\in C^1(\R)$ satisfy \eqref{eq:decay} and generate an
orthonormal wavelet basis of $L^2(\R)$. Let $Y$ be either a Banach
function space on $\R$ or one of the spaces $\Lambda_u^r(w)$ with
$W\in\Delta_2$, and assume that:
\begin{itemize}
 \item[(a)] the Hardy--Littlewood maximal operator is bounded on $Y$;
 \item[(b)] the dominated convergence theorem holds in $Y$, that is,
 $\norm{f_N}_Y\to0$ whenever $|f_N|\le g\in Y$ and $f_N\to0$ almost
 everywhere;
 \item[(c)] the sign-change operators extend to $Y$ and
 $\sup_\varepsilon\norm{M_\varepsilon}_{Y\to Y}<\infty$.
\end{itemize}
Then the wavelet system is an unconditional basis of $Y$. In particular,
this holds in the following cases:
\begin{itemize}
 \item[(i)] $Y=X$ is a separable r.i. Banach function space with
 $0<\beta_X\le\alpha_X<1$, a result due to Soardi \cite{Soardi};
 \item[(ii)] $Y=\Lambda_u^r(w)$ with $0< r<\infty$, $u\in A_\infty$,
 $w\in B_\infty^*$ and $W\in\Delta_2$, provided that $M$ is bounded on
 $\Lambda_u^r(w)$; in particular, $Y=L^{p,q}(u)$ with $1<p<\infty$,
 $1\le q<\infty$ and $u\in A_p$.
\end{itemize}
\end{proposition}

\begin{proof}
For every finite subset $F\subset\Z^2$, let $P_F$
denote the corresponding orthogonal projection in
$L^2(\R)$,
\[
 P_Ff=\sum_{(j,k)\in F}
 \langle f,\psi_{j,k}\rangle\psi_{j,k}.
\]
Since
\begin{equation}\label{eq:projection}
 P_F=\tfrac12(I-M_{\varepsilon(F)}),
\end{equation}
where $\varepsilon(F)$ equals $-1$ on $F$ and $1$ elsewhere, assumption (c), together with the triangle or quasi-triangle inequality in $Y$, implies that the
projections $P_F$ extend to uniformly bounded
operators on $Y$.  By a standard density argument, it is then enough to
prove that the wavelet expansion of every function in a dense subset of
$Y$ converges unconditionally in $Y$. The bounded rank-one projections
give the continuity of the coordinate functionals and the uniqueness of
the expansion, and they also show that each wavelet belongs to $Y$.

By (b), truncation followed by mollification shows that
$C_c^\infty(\R)$ is dense in $Y$; here we use that $\1_B\in Y$ for every
bounded set $B$. Let $f\in C_c^\infty(\R)$. Recall that
$\int_\R\psi=0$: otherwise, for all sufficiently negative $j$ and all
integers $k$ with $2^jk\in[1/4,3/4]$ we would have
$|\langle\1_{[0,1]},\psi_{j,k}\rangle|\ge c\,2^{j/2}$, and summing the
squares over these indices would contradict Bessel's inequality. By the
decay condition \eqref{eq:decay} and this cancellation property,
\[
 |\langle f,\psi_{j,k}\rangle|
 \le
 \begin{cases}
  2^{-j/2}\norm{\psi}_\infty\norm{f}_1,
  & j\ge0,\\[2mm]
  2^{3j/2}\norm{f'}_\infty
  \displaystyle\int_{\R}|y\psi(y)|\,dy,
  & j<0.
 \end{cases}
\]
Since $\sup_{z\in\R}\sum_{k\in\Z}|\psi(z-k)|<\infty$, it follows that
\[
 \sum_{k\in\Z}
 |\langle f,\psi_{j,k}\rangle\psi_{j,k}(x)|
 \le C_{f,\psi}2^{-|j|}.
\]
Thus the wavelet expansion of $f$ converges absolutely at every point
and, by its convergence in $L^2$, its sum coincides with $f$ almost
everywhere. On the other hand, the kernel estimate
\eqref{eq:wavelet-size} gives, for $\operatorname{supp}f\subset[-R,R]$
with $R\ge1$ and for $|x|>2R$,
\begin{align*}
 \sum_{j,k\in\Z}
 |\langle f,\psi_{j,k}\rangle\psi_{j,k}(x)|
 &\le C_\psi\int_{-R}^R
 \frac{|f(y)|}{|x-y|}\,dy\le \frac{2C_\psi\norm{f}_1}{|x|}.
\end{align*}
Combining both estimates, we conclude that
\begin{equation}\label{eq:waveletdom}
 \sum_{j,k\in\Z}
 |\langle f,\psi_{j,k}\rangle\psi_{j,k}(x)|
 \le \frac{C_{f,\psi}}{1+|x|}
 \le C_{f,\psi}\,M\1_{[-1,1]}(x).
\end{equation}
By (a), the right-hand side belongs to $Y$. Let $(F_N)_{N\ge1}$ be an
increasing sequence of finite subsets of $\Z^2$ whose union is $\Z^2$.
By \eqref{eq:waveletdom} and (b),
\[
 \left\|
 \sum_{(j,k)\notin F_N}
 |\langle f,\psi_{j,k}\rangle\psi_{j,k}|
 \right\|_Y\longrightarrow0,
\]
and this quantity dominates $\norm{f-P_Ff}_Y$ for every finite set
$F\supseteq F_N$. Hence the wavelet expansion of $f$ converges
unconditionally in $Y$.

\medskip

It remains to verify the assumptions in the two cases. In case (i),
(a) is Proposition~\ref{prop:LS}; (b) holds because separability is
equivalent to absolute continuity of the norm
\cite[Chapter~1, Corollary~5.6]{BS}; and (c) follows from
Proposition~\ref{prop:kernel} and Theorem~\ref{thm:mainCF}(i). In case
(ii), (a) holds by hypothesis, and by Proposition~\ref{prop:max1} when
$Y=L^{p,q}(u)$ with $u\in A_p$; (c) follows from (a),
Proposition~\ref{prop:kernel} and Theorem~\ref{thm:mainCF}(ii). To check
(b), let $|f_N|\le g\in\Lambda_u^r(w)$ with $f_N\to0$ almost everywhere.
Since $w\in B_\infty^*$ implies $W(t)\to\infty$ as $t\to\infty$, we have
$u(\{|g|>\lambda\})<\infty$ for every $\lambda>0$. Hence
$u(\{|f_N|>\lambda\})\to0$ for every $\lambda>0$, which gives
$(f_N)_u^*(t)\to0$ for every $t>0$, and the dominated convergence
theorem in $L^r(w)$, with majorant $g_u^*$, gives
$\norm{f_N}_{\Lambda_u^r(w)}\to0$.
\end{proof}

Together with the uniform estimates for the sign-change
operators, Proposition~\ref{prop:basis} completes the
proof of Theorem~\ref{thm:mainwavelets}.

\begin{remark}
The separability assumption in Theorem~\ref{thm:mainwavelets}(i)
is necessary for the basis property, but not for the
uniform boundedness of the sign-change operators.
\end{remark}

\appendix
\section{The weak-type constant for Calder\'on--Zygmund operators}\label{app:constants}\label{app:weak}

We include here the proof of Lemma~\ref{lem:weak}. The argument is
standard, and it is given to keep track of the numerical
constant $L_n(A,B)$.

\begin{proof}[Proof of Lemma~\ref{lem:weak}]
Let $\lambda>0$. The standard dyadic Calder\'on--Zygmund
decomposition of $f\in L^1\cap L^2$ at height
$\lambda/B$ gives $f=g+b$, with $b=\sum_j b_j$,
\[
 \norm{g}_\infty\le 2^n\lambda/B,\qquad
 \norm{g}_1\le\norm{f}_1,
\]
and
\[
 \sum_j\norm{b_j}_1\le 2\norm{f}_1,\qquad
 \sum_j|Q_j|\le B\norm{f}_1/\lambda.
\]
Here the cubes $Q_j$ are pairwise disjoint, and each
$b_j$ is supported on $Q_j$ and has mean zero. By Chebyshev's inequality and the $L^2$ boundedness of $T$,
\[
 |\{|Tg|>\lambda/2\}|
 \le\frac{4B^2}{\lambda^2}\norm{g}_2^2
 \le\frac{2^{n+2}B}{\lambda}\norm{f}_1.
\]
Moreover, the union of the dilated cubes
$\Omega^*=\bigcup_j 2\sqrt n Q_j$ satisfies
\[
 |\Omega^*|\le (2\sqrt n)^n\sum_j|Q_j|
 \le\frac{(2\sqrt n)^n B}{\lambda}\norm{f}_1.
\]

It remains to estimate the bad part outside $\Omega^*$.
If $z_j$ is the center of $Q_j$, then for $y\in Q_j$
and $x\notin 2\sqrt n Q_j$,
\[
 |y-z_j|\le\sqrt n\ell(Q_j)/2\le |x-z_j|/2.
\]
Thus, the smoothness condition in the second variable
gives
\begin{align*}
 \int_{(2\sqrt n Q_j)^c}|K(x,y)-K(x,z_j)|\,dx & \le A|y-z_j| \int_{|x-z_j|\ge\sqrt n\ell(Q_j)} \frac{dx}{|x-z_j|^{n+1}}\\
 &=n\gamma_n A|y-z_j|
 \int_{\sqrt n\ell(Q_j)}^\infty\frac{dr}{r^2}
 \le\frac{n\gamma_n A}{2}.
\end{align*}
By the cancellation of $b_j$ and Tonelli's theorem,
\begin{align*}
 \int_{(2\sqrt n Q_j)^c}|Tb_j(x)|\,dx
 &\le\int_{Q_j}|b_j(y)|
 \int_{(2\sqrt n Q_j)^c}
 |K(x,y)-K(x,z_j)|\,dx\,dy\\
 &\le\frac{n\gamma_n A}{2}\norm{b_j}_1.
\end{align*}
Since the series defining $b$ converges in $L^2$,
the $L^2$ boundedness of $T$ and Fatou's lemma yield
\[
 \int_{(\Omega^*)^c}|Tb(x)|\,dx
 \le\frac{n\gamma_n A}{2}\sum_j\norm{b_j}_1
 \le n\gamma_n A\norm{f}_1.
\]
Combining the preceding estimates and using
Chebyshev's inequality for the bad part, we obtain
\begin{align*}
 |\{|Tf|>\lambda\}|
 &\le|\{|Tg|>\lambda/2\}|+|\Omega^*|
 +\frac{2}{\lambda}
 \int_{(\Omega^*)^c}|Tb(x)|\,dx\\
 &\le\frac{L_n(A,B)}{\lambda}\norm{f}_1.
\end{align*}
The result extends to $L^1$ by density, with the
same constant.
\end{proof}

\section*{Declaration of generative AI use}

The authors used AI-assisted tools (ChatGPT and Claude) to improve the writing and mathematical exposition and to assist in checking the consistency of mathematical arguments,
notation, assumptions and references. The authors reviewed and edited the content and take full responsibility for this article.

\end{document}